\documentclass[11pt,a4paper]{article}

\usepackage[hmargin=2.2cm,vmargin=2.4cm]{geometry}
\usepackage{iftex}
\ifPDFTeX
  \usepackage[T1]{fontenc}
  \usepackage[utf8]{inputenc}
  \usepackage{amsmath,amssymb,amsthm}
  \usepackage{bm}
\else
  \usepackage[T1]{fontenc}
  
  \usepackage{amsmath,amssymb,amsthm}
  \usepackage{amsbsy}
  \newcommand{\bm}[1]{\pmb{#1}}
  \AtBeginDocument{%
    \usefont{T1}{lmr}{m}{n}%
    \usefont{OT1}{cmr}{m}{n}%
    \usefont{OML}{cmm}{m}{it}%
    \usefont{OMS}{cmsy}{m}{n}%
    \usefont{OMX}{cmex}{m}{n}%
    \usefont{U}{msa}{m}{n}%
    \usefont{U}{msb}{m}{n}%
    \DeclareFontShape{T1}{lmr}{m}{n}{<-7> ec-lmr6 <7-8.5> ec-lmr8 <8.5-9.5> ec-lmr9 <9.5-11> ec-lmr10 <11-> ec-lmr12}{}%
    \DeclareFontShape{T1}{lmr}{m}{it}{<-> ec-lmri10}{}%
    \DeclareFontShape{T1}{lmr}{m}{sl}{<-> sub * lmr/m/it}{}%
    \DeclareFontShape{T1}{lmr}{m}{sc}{<-> sub * lmr/m/n}{}%
    \DeclareFontShape{T1}{lmr}{bx}{n}{<-11> ec-lmbx10 <11-> ec-lmbx12}{}%
    \DeclareFontShape{T1}{lmr}{bx}{it}{<-> sub * lmr/bx/n}{}%
    \DeclareFontShape{T1}{lmr}{bx}{sl}{<-> sub * lmr/bx/n}{}%
    \DeclareFontShape{T1}{lmr}{b}{n}{<-> sub * lmr/bx/n}{}%
    \DeclareFontShape{OT1}{cmr}{m}{n}{<-6.5> cmr6 <6.5-7.5> cmr7 <7.5-9> cmr8 <9-> cmr10}{}%
    \DeclareFontShape{OT1}{cmr}{bx}{n}{<-9> cmbx8 <9-> cmbx10}{}%
    \DeclareFontShape{OML}{cmm}{m}{it}{<-7> cmmi6 <7-9> cmmi8 <9-11.5> cmmi10 <11.5-> cmmi12}{}%
    \DeclareFontShape{OMS}{cmsy}{m}{n}{<-7> cmsy6 <7-9> cmsy8 <9-> cmsy10}{}%
    \DeclareFontShape{OMX}{cmex}{m}{n}{<-> cmex10}{}%
    \DeclareFontShape{U}{msa}{m}{n}{<-> msam10}{}%
    \DeclareFontShape{U}{msb}{m}{n}{<-> msbm10}{}%
    \normalfont
  }
\fi
\usepackage{xcolor}
\usepackage[colorlinks=true,linkcolor=blue,citecolor=blue,urlcolor=blue]{hyperref}
\def\dis{\displaystyle}
\def\jnt{\dis\int}
\def\jjnt{\jnt\!\!\!\!\jnt}

\newtheorem{theorem}{Theorem}[section]
\newtheorem{corollary}[theorem]{Corollary}
\newtheorem{lemma}[theorem]{Lemma}

\newtheorem{definition}[theorem]{Definition}
\newtheorem{remark}[theorem]{Remark}
\numberwithin{equation}{section}

\DeclareMathOperator{\argmin}{argmin}
\DeclareMathOperator{\spann}{span}

\begin{document}

\begin{center}
{\LARGE\bfseries On Pareto and Nash equilibria for Boussinesq fluids governed by multiplicative controls\par}
\vspace{1.2em}
{\large E. Fern\'andez-Cara$^{a}$, J. L\'imaco$^{b,*}$, D. Menezes$^{c,d}$, Y. Thamsten$^{b}$, J. C. Barreira$^{e}$\par}
\vspace{0.8em}
{\small\itshape
$^{a}$Dpto.\ EDAN and IMUS, Universidad de Sevilla, Sevilla, Spain\\
$^{b}$Instituto de Matem\'atica e Estat\'istica, Universidade Federal Fluminense, Niter\'oi, RJ, Brasil\\
$^{c}$Chair for Dynamics, Control, Machine Learning, and Numerics, Alexander von Humboldt-Professorship, Department of Mathematics, Friedrich-Alexander-Universit\"at Erlangen-N\"urnberg, Erlangen, Germany\\
$^{d}$Departamento de Ci\^encia e Tecnologia, Universidade Federal Rural do Semi-\'Arido, Cara\'ubas, RN, Brasil\\
$^{e}$Instituto de Matem\'atica e Estat\'istica, Universidade do Estado do Rio de Janeiro, Rio de Janeiro, RJ, Brasil\par}
\vspace{0.6em}
{\small
$^{*}$Corresponding author.\\
\textit{E-mail addresses:}
\href{mailto:cara@us.es}{cara@us.es} (E. Fern\'andez-Cara),
\href{mailto:jlimaco@id.uff.br}{jlimaco@id.uff.br} (J. L\'imaco),
\href{mailto:denilson.menezes@ufersa.edu.br}{denilson.menezes@ufersa.edu.br} (D. Menezes),
\href{mailto:ythamsten@id.uff.br}{ythamsten@id.uff.br} (Y. Thamsten),
\href{mailto:joao.barreira@ime.uerj.br}{joao.barreira@ime.uerj.br} (J.C. Barreira).\par}
\vspace{0.4em}
{\scriptsize\itshape Published in Nonlinear Analysis: Real World Applications 96 (2027) 104810, \href{https://doi.org/10.1016/j.nonrwa.2026.104810}{https://doi.org/10.1016/j.nonrwa.2026.104810}\par}
\end{center}

\vspace{0.5em}
\hrule
\vspace{0.8em}
\begin{abstract}
\noindent In this work, we analyze Pareto and Nash equilibrium problems in an optimal control setting for a generalized Boussinesq model describing the evolution of the velocity field, the pressure and the temperature of a viscous, incompressible fluid subject to thermal effects.
The system features multiplicative controls acting simultaneously in the velocity and temperature equations, thereby creating a tightly coupled dynamical setting in which strategic interactions naturally emerge.
The main contributions are as follows:
(a) We show that the control-to-state mapping is of class~$C^\infty$ with respect to the~$L^\infty$ norm of the controls; (b) we present and analyze a framework to address multiple control criteria: by assigning positive weights to each criterion, the multi-criteria problem is reduced to a single minimization problem, whose solutions are shown to exist for every choice of the weights and to be Pareto optimal controls; (c) finally, we show that the competitive multiplayer model associated with the system, equipped with quadratic cost functions and appropriate control sets, admits at least one Nash quasi-equilibrium, which can be appropriately characterized by a coupled optimality system.


\end{abstract}
\vspace{0.6em}
\hrule
\vspace{1.2em}
\section{Introduction and control model} \label{sec:intro}

   Originating in Game Theory, multi-objective problems have led to several notions of equilibrium, many of which were initially inspired by economic models.
   These notions play a fundamental role in settings involving multiple decision-makers and correspond to different strategies.
   Among the most prominent are the non-cooperative strategy introduced by Nash~\cite{Nash,EssaysonGameTheory}, the cooperative Pareto optimality principle~\cite{Pareto1896}, and the hierarchical Stackelberg strategy~\cite{Stackelberg1934}.

   In classical control theory, one typically considers a differential equation or a state-space system together with a control whose purpose is to achieve a predetermined objective.
   In general, this objective consists of minimizing a cost functional over a prescribed class of admissible controls.

   A different situation arises when multiple, often conflicting, objectives are taken into account.
   In this case, one seeks to determine whether it is possible to steer the system state toward a desired configuration by means of controls that simultaneously address these objectives.
   For instance, when the cost functional is composed of several terms, it is not evident that a simple weighted sum provides an appropriate optimization criterion.
   These settings naturally involve the presence of multiple control agents acting on the system.

   These scenarios give rise to multi-objective control problems, which differ fundamentally from the single-objective framework in that several criteria must be addressed simultaneously and competing interests may coexist.
   Consequently, the selection of admissible controls may follow distinct strategic principles, depending on the underlying structure of the problem.
   This interplay between control theory and equilibrium concepts from game theory leads to significant analytical and computational challenges.

   Within the framework of PDE constrained control, the incorporation of equilibrium notions is relatively recent.
   Nevertheless, the seminal contributions of Lions~\cite{Lions1986,Lions1994} laid the groundwork for integrating game-theoretic ideas.
   Subsequent studies have investigated the existence, characterization and numerical realization of equilibria in increasingly complex dynamical regimes.
   For instance, \cite{RAMOS2002} and~\cite{RAMOS2003} address the numerical solution of multi-objective control problems governed by linear and nonlinear PDEs, respectively, with particular emphasis on the computation of Nash equilibria.

   In optimal control problems where controls must simultaneously satisfy multiple criteria, the notion of optimality strongly depends on the prescribed objectives.
   This naturally leads to different equilibrium concepts, which may be \emph{cooperative}, when the controls act jointly to achieve common goals, or \emph{non-cooperative}, when each control seeks to optimize its own performance independently.

   More precisely, consider~$m$ cost functionals~$J_i$ to be minimized.
   In the Nash formulation, we search for a collection of controls~$v_i$, $i = 1, \dots, m$, such that each control minimizes exclusively the~$i$-th corresponding functional.
   Under standard regularity assumptions on the~$J_i$ and in the absence of additional constraints, a Nash equilibrium point satisfies
   \begin{equation*}
D_{i} J_i(v_1, \ldots, v_m) = 0, \quad i = 1, \ldots, m.
   \end{equation*}

   On the other hand a Pareto equilibrium is a~$m$-tuple~$(v_1, \ldots, v_m)$ such that there exists no other admissible~$(v_1', \ldots, v_m')$ at which all the associated costs values~$J_i(v_1', \ldots, v_m')$ decrease, at least one of them strictly.
   When the functionals~$J_i$ are sufficiently regular and no constraint is imposed, any Pareto optimal control must satisfy the necessary condition
   \begin{equation*}
\sum_{i=1}^m \lambda_i\, D_{{j}} J_i(v_1, \ldots, v_m) = 0 , \qquad j = 1, \ldots, m,
   \end{equation*}
for some nonnegative~$\lambda_i$ satisfying~$\sum_{i=1}^m \lambda_i = 1$ (here, $D_j$ denotes the derivative with respect to~$v_j$).
   This condition arises from a convex scalarization of the multi-objective problem and is only necessary; in general, it does not guarantee Pareto optimality, unless~$\sum_{i=1}^m \lambda_i J_i$ is convex and the weights~$\lambda_i$ are positive.

   A detailed discussion of the properties and interpretations of Pareto and Nash equilibria in control problems can be found in~\cite{FERNANDEZCARA2022165}, where multi-criteria control problems for PDE-governed systems are studied, with particular emphasis on the heat and wave equations.
   That work addresses both multi-objective optimal control problems, focused on the characterization of equilibrium control-state pairs, and hierarchical controllability problems, in which suitable strategies are designed to steer the system toward a desired target and fulfill additional cost criteria.

   From a numerical perspective, related issues are investigated in~\cite{CARVALHOCARA2020}, where a method for bi-objective optimal control problems for the wave equation is proposed, focusing on the computation of Pareto and Nash equilibria.
   The approach combines finite element methods for spatial discretization, finite difference schemes in time and gradient-based algorithms for solving the resulting discrete control problems.
   In~\cite{CARVALHOCARALIMACO2025}, Pareto equilibria in bi-objective optimal control problems were investigated, with distributed controls operating in a small subregion of the domain.
   The analysis encompasses systems governed by linear and semilinear heat equations, as well as models with multiplicative controls.
   Additionally, the authors develop numerical methods and exhibit several satisfactory experiments.

   In a hierarchical setting, the Stackelberg-Nash strategy arises when we apply the following two-step process:
   
\begin{enumerate}

\item We work with controls of two kinds: leaders~$f$ and followers~$v_i$.
   For each fixed leader, we look for a Nash equilibrium.
   This allows to establish a mapping that associates to each leader one or several Nash equilibria.

\item Then, the ``good'' leader is chosen according to a specific criterion (for instance, by requiring a controllability condition).

\end{enumerate}

   In this framework, exact controllability results have been established in~\cite{ArarunaCara2020} for both linear and semilinear parabolic equations.
   
   More recently, the local null controllability of a parabolic equation with degenerate diffusion and a nonlocal term using a Stackelberg-Nash strategy with one leader control and two followers is established in~\cite{LIMACO2026}.
   The analysis combines Carleman estimates for the linearized system with {\it Liusternik's Inverse Function Theorem} to handle the nonlinearity, the nonlocal term being responsible for a multiplicative coupling in the optimality system.

   Within the class of equations arising in fluid dynamics, let us mention~\cite{ARARUNACARASILVA2024}, that contains results on the control of the Burgers' equation.
   There, the authors first analyze a bi-objective optimal control problem and subsequently investigate hierarchical Stackelberg-Nash controllability.
   These results extend earlier analyses developed for linear and semilinear heat equations and can be regarded as a first step toward the study of similar control problems for Navier--Stokes equations.
   
   Further contributions include~\cite{CARAIRENE2020}, with a study of the existence and characterization of Pareto equilibria and~\cite{CARA2021}, which deals with Nash equilibria (and quasi-equilibria) for similar PDEs.
   In both works, the associated optimality systems are derived, iterative numerical schemes are proposed and convergence analysis is supported by numerical experiments.

   Still in the context of fluids, in~\cite{LUZ2024} the authors investigated a Stackelberg control strategy for the Boussinesq system with two controls:
   a leader control aimed at achieving null controllability and a follower whose objective is to keep the state close to a prescribed trajectory.
   By solving the optimal control problem associated with the follower, they establish the local null controllability of a coupled forward-backward Boussinesq-type system using suitable weighted functionals and observability estimates derived from Carleman inequalities.

   Motivated by these developments and in particular by recent advances in equilibrium-based control strategies for PDEs, the main goal of this work is to investigate Pareto and Nash equilibria for a class of generalized Boussinesq fluid-chemical models subject to multiplicative controls.
   In contrast to most existing contributions, the control variables act multiplicatively in both the fluid and chemical equations, leading to a strongly coupled nonlinear system.
   We establish the existence and characterization of Pareto and Nash equilibria, we derive the corresponding optimality systems and we discuss the analytical challenges induced by the multiplicative structure.
   
   Specifically, let~$T>0$ be a fixed time horizon and let~$\Omega \subset \mathbb{R}^d$ be a bounded smooth domain, with~$d = 2$ or~$d = 3$.
   We set~$Q:= \Omega \times \left]0,T\right[$ and~$\Sigma := \partial\Omega \times \left]0,T\right[$.
   
   The model we study comprises the evolution of the velocity field~$\bm{u} = \bm{u}(x,t)$ of a fluid containing a chemical substance whose concentration is given by~$\theta = \theta(x,t)$:
      \begin{equation} \label{eq:mainModel}
   \begin{cases}\dis
      \bm{u}_t - \nu \Delta \bm{u} + \left( \bm{u} \cdot \nabla \right) \bm{u} + \nabla p = \theta \bm{g} + v\bm{u} &\text{ in } Q,
      \\ \dis
      \theta_t - \sigma \Delta \theta + \bm{u} \cdot \nabla \theta = w\theta, &\text{ in } Q
      \\ \dis
      \nabla \cdot \bm{u} = 0 &\text{ in } Q,
      \\ \dis
      \bm{u} = 0 \text{ and } \frac{\partial\theta}{\partial\bm{\nu}} = 0 &\text{ on } \Sigma,
      \\ \dis
      \bm{u}|_{t=0} = \bm{u}_0 \text{ and } \theta|_{t=0} = \theta_0 &\text{ in } \Omega,
   \end{cases}
     \end{equation}
where~$\bm{g} \in L^\infty(Q)^d$, $(v,w)$ is the control, ranging over an admissible control set~$\mathcal{U} \subset \left[L^\infty(Q)\right]^2$, assumed to be closed in~ $L^2(Q)^2$ and convex, $(\bm{u}_0, \theta_0)$ is the initial state and~$\nu$ and~$\sigma$ are positive constants.

   Note that, unlike traditional additive controls, the multiplicative controls~$v$ and~$w$ respectively act directly on the state variables~$\bm{u}$ and~$\theta$.
   This gives rise to a strongly coupled and nonlinear dynamics and indicates that the effectiveness of the control intrinsically depends on the current state of the fluid.

\subsection{Recent developments in Boussinesq system control}

   Boussinesq systems are widely used in fluid mechanics to describe buoyancy-driven flows, natural convection and other phenomena where variations in temperature have an influence on fluid motion.

   Let us recall a brief list of works dealing with this model in the context of control theory.

   Regarding null controllability results in fluid mechanics based on Carleman estimates, we start with~\cite{CARAGUERREROPUEL2006}, where the authors investigated controllability problems for Navier-Stokes and Boussinesq-type systems with distributed controls supported on small subsets of the domain.
   After linearization, by establishing global Carleman estimates for the solutions to the associated adjoint systems, the authors obtained local null and local exact to the trajectories controllability results, as well as global results for truncated approximations.
   
   Still concerning null controllability, several years later~\cite{DANYJUANMIGUEL2018} addressed a model that generalizes the Boussinesq equation and incorporates local and nonlocal nonlinearities.
   In this model, the usual transport terms and the turbulent viscosity depend on the global energy dissipated in space by the mean flow.
   The authors showed that the~$d$-systems are locally controllable by means of controls with~$d-1$ nonzero components in an arbitrary control domain.

   More recently, \cite{DANYCARALIMACO2024} addressed the local null controllability, with distributed controls supported on small sets, of the full Boussinesq system (in this case, the quadratic viscous terms are retained on the right-hand side of the heat equation).

   In a complementary direction, an optimal control problem governed by a generalized Boussinesq model is investigated in~\cite{BOLDRINICARAROJAS2007}.
   There, the main objective was to determine the minimal amount of heat required to optimize, in specific subregions of the domain, both the velocity field and the temperature distribution of the fluid.

   Focusing on exact controllability, \cite{Montoya2020} established local exact controllability results for a specific class of trajectories of the Boussinesq system, considering nonlinear boundary conditions of the Navier-slip kind and internal controls with some                                                                                 vanishing components.
   It was shown that, in two dimensions, controllability is achieved with a single control acting on the heat equation, whereas in three dimensions, two scalar controls are required.

  Finally, in continuity with this line of research, the global exact controllability results to trajectories of the Boussinesq system in smooth bounded domains, in two and three dimensions is established in~\cite{SILVACARAKEVIN2023}.
  In this study, the fluid velocity field must satisfy a Navier slip-with-friction boundary condition and a Robin boundary condition is imposed on the temperature.
  It is assumed that one can act on the velocity and the temperature on a small portion of the boundary.
  By transforming the boundary control into a distributed control, the authors obtained global approximate controllability and then local controllability, extending classical controllability techniques for the Euler system.

\subsection{Outline}

   This work is organized as follows.
   
   In Section~\ref{sec:WP}, the well-posedness of the system is reviewed by introducing fundamental assumptions that guarantee the existence, uniqueness and regularity of the solutions to the considered model, thereby providing the analytical foundation for subsequent analysis.

   In Section~\ref{sec:ControlToState}, we analyze the mathematical properties of the control-to-state mapping, showing that the solution exhibits sufficient regularity with respect to the control.
   The existence and estimates of solutions to the linearized system are established, as well as the G\^ateaux differentiability of the control-to-state mapping.
    We then prove that this mapping is in fact of class~$C^\infty$ with respect to the~$L^\infty$-norm of the control (which provides the existence of second order derivatives of the state) and we establish a weak-to-strong continuity property later used to prove the existence of equilibria. Moreover, the adjoint system is introduced.
   Its solvability provides the basis for the subsequent characterization of Pareto equilibria and optimality conditions.

   Section~\ref{sec:quasiPareto} addresses the multi-objective control problem associated with~\eqref{eq:mainModel}.
   Pareto equilibria are analyzed through reduction to a scalar optimization via a weighted combination of the objectives.
    We prove that, for every choice of the weights, the weighted functional possesses a minimizer, which is a Pareto equilibrium, so that Pareto equilibria exist with no condition on the parameters of the problem.
   First and second order optimality conditions are derived.
   Pareto quasi-equilibria are characterized via a fixed-point equation, and conditions under which the weighted functional is strictly convex, so that its unique minimizer is the unique Pareto quasi-equilibrium with the given weights, are established; these last results, which rest on the coercivity of the second derivative in the~$L^2$-norm, are proved for~$d=2$, the three-dimensional case being discussed in Remark~\ref{rem:3D}.

   In Section~\ref{sec:NE}, we analyze a system with multiple competing agents, in which each player chooses his/her controls to minimize individual costs while interacting with the others' strategies.
   The concept of Nash equilibrium is introduced and characterized by means of G\^ateaux derivatives and a coupled system of state and adjoint equations.
   Under suitable assumptions on the control sets, the existence of at least one Nash equilibrium is proved.
   The argument reduces in fact to the search of a fixed-point of a mapping associated with each player's optimization problem.

   Section~\ref{sec:Conclusions} summarizes the main results obtained throughout the work, discusses their theoretical implications and outlines possible directions of future research.

\section{Well-posedness of the main model} \label{sec:WP}

   Let us introduce some spaces that are standard in the analysis of incompressible fluid flows and will be used throughout the paper:
   \[
H:=\lbrace \bm{u}\in L^{2}(\Omega)^{d}: \nabla\cdot \bm{u}=0\  \text{in}\ \Omega, \ \bm{u}\cdot\bm{n}=0\ \ \text{on}\ \partial\Omega\rbrace
   \]
and
   \[
V:=\lbrace \bm{u}\in W^{1,2}_{0}(\Omega)^{d}:\nabla\cdot \bm{u}=0\  \text{in}\ \Omega\rbrace,
   \]
where~$\bm{n}$ is the unit normal vector exterior to~$\partial\Omega$ and~$W^{1,2}_{0}(\Omega)$ is the closure of the space of compactly supported~$C^\infty$ functions in~$\Omega$ in the standard Sobolev space~$W^{1,2}(\Omega)$.

   In the sequel, we will denote by~$\| \cdot \|$ and~$(\cdot\,,\cdot)$ respectively the norm and the scalar product in~$L^2$ spaces. The symbol~$C$ will stand for a generic positive constant.
   
   {For a Banach space~$X$, $W^{-1,\infty}(0,T;X)$ denotes the space of $X$-valued distributions on~$]0,T[$ of the form~$f = F_t$, with~$F \in L^\infty(0,T;X)$;
   on the other hand $C^0_w([0,T];X)$ denotes the space of weakly continuous functions from~$[0,T]$ into~$X$.
   We denote by~$P_H : L^2(\Omega)^d \to H$ the Leray (orthogonal) projector, by~$A := -P_H\Delta$ the {\it Stokes operator,} with domain~$D(A) := V \cap H^2(\Omega)^d$ (recall that~$\|\bm{u}\|_{H^2(\Omega)^d} \leq C\|A\bm{u}\|$ for all~$\bm{u} \in D(A)$) and we set~$L^2_0(\Omega) := \{ p \in L^2(\Omega) : \int_\Omega p\,dx = 0 \}$.
   We also denote by~$A_N := -\Delta$ the {\it Neumann Laplacian,} with domain
   $$
D(A_N) := \left\{ \eta \in H^2(\Omega) : \frac{\partial\eta}{\partial\bm{\nu}} = 0 \ \text{ on } \ \partial\Omega \right\}.
   $$
   Note that~$D(A_N)$ is a closed subspace of~$H^2(\Omega)$.
   }

   {In~\eqref{eq:mainModel}, we will assume that~$\bm{g} \in L^\infty(Q)^d$ and we will take~$(\bm{u}_0,\theta_0)$ either in~$H \times L^2(\Omega)$ or in~$V \times H^1(\Omega)$.}
   
   We will consider the following bases:
\begin{itemize}
   \item[(i)] The eigenfunctions~$\bm{\xi}_1, \bm{\xi}_2, \dots$ of the Stokes operator~$A$, orthonormal in~$H$ and orthogonal in~$V$.
   \item[(ii)] The eigenfunctions~$\eta_1, \eta_2, \dots$ of the Neumann Laplacian, orthonormal in~$L^2(\Omega)$ and orthogonal in~$H^1(\Omega)$.
\end{itemize}

   {Let~$\mathcal{U} \subset \left[ L^\infty(Q) \right]^2$ be a non-empty set, closed in~$L^2(Q)^2$ and convex.}
   For each~$m \geq 1$, we set~$V_m := \spann\left\{\bm{\xi}^1,...,\bm{\xi}^m\right\}$, $W_m := \spann\left\{ \eta^1,...,\eta^m\right\}$ and~$E_m := V_m \times W_m$ and we search for a solution~$(\bm{u}^m,\theta^m) : \left[0,T\right] \rightarrow E_m$ to the~$m$-th Galerkin approximation
   \begin{equation} \label{eq:FinDimApprox}
   \begin{cases}
   \left(\bm{u}^m_t,\bm{\xi} \right) + \nu \left(\bm{u}^m,\bm{\xi}\right)_V + \left(\left(\bm{u}^m\cdot \nabla\right)\bm{u}^m, \bm{\xi} \right) = \left(\theta^m\bm{g} + v \bm{u}^m,\bm{\xi}\right)
   \quad \forall \bm{\xi} \in V_m,\\
   \left(\theta^m_t, \eta \right) + \sigma \left( \nabla \theta^m, \nabla \eta \right) + \left( \bm{u}^m\cdot \nabla\theta^m, \eta \right) = \left( w \theta^m, \eta \right)
   \quad \forall \eta \in W_m,\\
   \bm{u}^m(0) = \bm{u}_{0,m} , \ \ \theta^m(0) = \theta_{0,m},
   \end{cases}
   \end{equation}
where~$(v,w) \in \mathcal{U}$, $(\bm{u}_{0m},\theta_{0m}) = \mathbb{P}_m\left(\bm{u}_0,\theta_0\right)$ and~$\mathbb{P}_m : H \times L^2(\Omega) \rightarrow E_m$ is the usual orthogonal projector.

   It is straightforward to deduce that there exist~$T_m \in \left]0,T\right]$ and a unique solution~$(\bm{u}_m,\theta_m)$ to~\eqref{eq:FinDimApprox} on~$\left[0,T_m\right[$.
   These approximate solutions are in fact globally defined on~$\left]0,T\right[$ and a standard process shows that, after extracting a subsequence, they converge in an appropriate sense to a solution to~\eqref{eq:mainModel}.
   Furthermore, for some~$T^* \leq T$, the solution is regular in~$\Omega \times ]0,T^*[$, so that the PDEs in~\eqref{eq:mainModel} are satisfied in a strong sense (that is, a.e.) in that set.
   
   For clarity, all this is made precise in the following results:

\begin{theorem} \label{lem:weakSolnMainModel}
   For every~$(v,w) \in \mathcal{U}$ and every~$(\bm{u}_0,\theta_0) \in H \times L^2(\Omega)$, the Boussinesq system~\eqref{eq:mainModel} possesses a weak solution~$(\bm{u},p,\theta)$, in the sense that this triplet satisfies
   $$
\begin{cases}
\bm{u}\in C^0_w(\left[0,T\right];H) \cap L^2(0,T;V) \cap W^{1,4/3}(0,T;V^\prime),\, p \in W^{-1,\infty}(0,T;{ L^2_0(\Omega)}), \\
\theta \in C^0_w(\left[0,T\right];L^2(\Omega)) \cap L^2(0,T;H^1(\Omega)) \cap W^{1,4/3}(0,T;H^1(\Omega)^\prime),
\end{cases}
   $$
and
   $$
\begin{cases}
\left\langle \bm{u}_t, \bm{\xi} \right\rangle_{V^\prime \times V} + \nu\left( \bm{u},\bm{\xi} \right)_V + \left( \left(\bm{u}\cdot \nabla\right) \bm{u},\bm{\xi} \right) = \left( \theta \bm{g} + v \bm{u}, \bm{\xi}\right)
\ \text{ a.e.\ in } \ (0,T), \ \ \forall \bm{\xi} \in V , \\
\left\langle \theta_t, \eta \right\rangle_{H^1(\Omega)^\prime \times H^1(\Omega)} + \sigma\left( \nabla \theta, \nabla \eta\right) + \left( \bm{u}\cdot \nabla \theta, \eta \right) = \left( w\theta, \eta\right)
\ \text{ a.e.\ in } \ (0,T), \ \ \forall \eta \in H^1(\Omega) , \\
\bm{u}|_{t=0} = \bm{u}_0 , \ \ \theta|_{t=0} = \theta_0 .
\end{cases}
   $$
for all~$(\bm{\xi},\eta) \in V \times H^1(\Omega)$ a.e.~in~$\left[0,T\right]$. If~$d=2$, this weak solution is unique and satisfies
   $$
\bm{u}_t \in L^2(0,T;V^\prime) \ \text{ and } \ \theta_t \in L^2(0,T;H^1(\Omega)^\prime),
   $$
whence in fact~$\bm{u} \in C^0\left( \left[0,T\right]; H \right)$ and~$\theta \in C^0\left( \left[0,T\right] ; L^2(\Omega) \right)$.
\end{theorem}

{ 
\begin{remark}[On the pressure] \label{rem:pressure}
   {\rm The pressure in Theorem~\ref{lem:weakSolnMainModel} is recovered a posteriori by the classical argument in~\cite[Chap.~III, Sect.~3.5, ``Introduction of the pressure'']{temam2001navier} (see also~\cite[Chap.~III, Sect.~1.5]{temam2001navier} for the linear case).
   For every~$t \in [0,T]$, the functional
   $$
\bm{G}(t) := \bm{u}(t) - \bm{u}_0 + \int_0^t \left[ -\nu\Delta\bm{u} + \nabla\cdot(\bm{u}\otimes\bm{u}) - \theta\bm{g} - v\bm{u} \right] ds
   $$
   vanishes on~$V$, by the weak formulation, and belongs to~$C^0([0,T];H^{-1}(\Omega)^d)$.
   Indeed, $(\bm{u}\cdot\nabla)\bm{u} = \nabla\cdot(\bm{u}\otimes\bm{u})$, with~$\bm{u}\otimes\bm{u} \in L^{4/3}(0,T;L^2(\Omega)^{d\times d})$ for~$d \leq 3$, so that the integral term is absolutely continuous with values in~$H^{-1}(\Omega)^d$; on the other hand $\bm{u} \in C^0_w([0,T];H)$ and the embedding~$L^2(\Omega)^d \hookrightarrow H^{-1}(\Omega)^d$ is compact, whence~$\bm{u} \in C^0([0,T];H^{-1}(\Omega)^d)$.
   By De Rham's Lemma~\cite[Chap.~I, Prop.~1.1 and~1.2]{temam2001navier}, there exists a unique~$P(t) \in L^2_0(\Omega)$ such that~$\bm{G}(t) = -\nabla P(t)$, with~$\|P(t)\| \leq C\|\bm{G}(t)\|_{H^{-1}(\Omega)^d}$.
   Hence~$P \in C^0([0,T];L^2_0(\Omega))$ and the pressure is~$p := P_t \in W^{-1,\infty}(0,T;L^2_0(\Omega))$; differentiating in time the identity~$\bm{G}(t) = -\nabla P(t)$ gives the first equation in~\eqref{eq:mainModel} in~$\mathcal{D}'(Q)^d$.
   For the strong solutions of Theorem~\ref{eq:MainExistence} one has~$\nabla p = -\bm{u}_t + \nu\Delta\bm{u} - (\bm{u}\cdot\nabla)\bm{u} + \theta\bm{g} + v\bm{u} \in L^2(0,T^*;L^2(\Omega)^d)$, whence~$p \in L^2(0,T^*;H^1(\Omega) \cap L^2_0(\Omega))$.
}\end{remark}
}

\begin{theorem} \label{eq:MainExistence}
   { Let~$(v,w) \in \mathcal{U}$ and~$(\bm{u}_0,\theta_0) \in V \times H^1(\Omega)$ be given.}
   There exists~$T^* {\in \left]0,T\right]}$, {depending only on~$\nu$, $\sigma$, $\Omega$, $\|\bm{g}\|_{L^\infty(Q)^d}$, $\|(v,w)\|_{L^\infty(Q)^2}$ and~$\|(\bm{u}_0,\theta_0)\|_{V \times H^1(\Omega)}$,} such that system~\eqref{eq:mainModel} admits a unique strong solution~$(\bm{u},p,\theta)$ in~$\Omega \times ]0,T^*[$, i.e.\ the following regularity properties are fulfilled
   $$
\begin{cases}\dis
\bm{u} \in L^2\left(0,T^*;D(A)\right) \cap C^0\left( \left[0,T^*\right];V \right) \cap H^1\left(0,T^*;H\right), \ \ p \in L^2(0,T^*;H^1(\Omega) {\cap L^2_0(\Omega)}) ,
\\ \dis
\theta \in L^2\left(0,T^*;{D(A_N)}\right) \cap C^0\left( \left[0,T^*\right];H^1(\Omega) \right) \cap H^1\left(0,T^*;{ L^2(\Omega)}\right) 
\end{cases}
   $$
and the two PDEs in~\eqref{eq:mainModel} are satisfied a.e.~in~$\Omega \times ]0,T^*[$.

   Moreover, if~$d=2$ { or~$d=3$ and~$\|(\bm{u}_0,\theta_0)\|_{V \times H^1(\Omega)} \leq \delta$, for some~$\delta > 0$ depending only on~$\nu$, $\sigma$, $\Omega$, $T$, $\|\bm{g}\|_{L^\infty(Q)^d}$ and~$\|(v,w)\|_{L^\infty(Q)^2}$}, the result holds for~$T^* = T$.

   {Furthermore, one has the a priori estimate
   \begin{equation} \label{eq:aprioriStrong}
\begin{aligned}
\|\bm{u}\|_{L^\infty(0,T^*;V)} &+ \|\bm{u}\|_{L^2(0,T^*;D(A))} + \|\bm{u}_t\|_{L^2(0,T^*;H)} \\
&+ \|\theta\|_{L^\infty(0,T^*;H^1(\Omega))} + \|\theta\|_{L^2(0,T^*;D(A_N))} + \|\theta_t\|_{L^2(0,T^*;L^2(\Omega))} \leq C ,
\end{aligned}
   \end{equation}
   where~$C>0$ depends only on~$\nu$, $\sigma$, $\Omega$, $T$, $\|\bm{g}\|_{L^\infty(Q)^d}$, $\|(\bm{u}_0,\theta_0)\|_{V \times H^1(\Omega)}$ and~$\|(v,w)\|_{L^\infty(Q)^2}$, and is nondecreasing with respect to this last quantity.
   In particular, if~$R>0$ and~$\|(v,w)\|_{L^\infty(Q)^2} \leq R$, then~$T^*$, $\delta$ and~$C$ can be chosen depending on~$R$, but not on the individual control~$(v,w)$.}
   \end{theorem}

   The proofs of these results are standard{, see for instance~\cite[Chap.~III, Theorems~3.1--3.2 and~3.5--3.8]{temam2001navier} and~\cite[Chap.~V]{boyer2012mathematical} for the Navier--Stokes equations and~\cite{morimoto1992nonstationary,lorca1999initial} for the Boussinesq system (see also~\cite{BOLDRINICARAROJAS2007} for a generalized model).
   Theorem~\ref{lem:weakSolnMainModel} follows from the Galerkin schemes~\eqref{eq:FinDimApprox}, uniform energy estimates and compactness, the terms~$v\bm{u}$ and~$w\theta$ being lower order perturbations since~$(v,w) \in L^\infty(Q)^2$;
   the weak continuity in time is a consequence of~\cite[Chap.~III, Lemma~1.4]{temam2001navier}.}
   
   {Observe that the Neumann condition is inherited from the approximate solutions:
   one has~$\theta^m(t) \in D(A_N)$ for every~$t$, since the~$\eta_j$ are eigenfunctions of~$A_N$, and~$L^2(0,T^*;D(A_N))$ is a closed, hence weakly closed, subspace of~$L^2(0,T^*;H^2(\Omega))$;
   this is also what makes~$-\Delta\theta^m$ an admissible test function in~\eqref{eq:FinDimApprox} and allows one to use the~$H^2$-regularity of the Neumann problem in the corresponding estimates.
   Alternatively, for $t$~a.e., one has~$\theta(\cdot\,,t) \in H^2(\Omega)$ and from Green's formula, the weak formulation of Theorem~\ref{lem:weakSolnMainModel} gives
   $$
\int_{\partial\Omega} \frac{\partial\theta}{\partial\bm{\nu}}\,\eta \,dS = 0 \quad \forall \eta \in H^1(\Omega) ,
   $$
   whence~$\partial\theta/\partial\bm{\nu} = 0$ a.e.\ on~$\partial\Omega$, the traces of~$H^1(\Omega)$ being dense in~$L^2(\partial\Omega)$.
   In other words, the Neumann condition is the natural boundary condition associated with the weak formulation, which is why the test functions~$\eta$ range over the whole of~$H^1(\Omega)$ and~$\theta_t$ is taken in~$H^1(\Omega)^\prime$, and not in~$H^{-1}(\Omega)$.}

\section{The control-to-state mapping} \label{sec:ControlToState}

   In this section we introduce the control-to-state mapping and we establish its mathematical properties;
   in particular, we prove that it is smooth.
   This will provide a rigorous justification of the use of the linearized system when the control undergoes a small perturbation.
   
   In the sequel, it will be assumed that for every~$(v,w) \in \mathcal{U}$ the nonlinear system~\eqref{eq:mainModel} admits a unique strong solution~$(\bm{u},p,\theta) \in \mathcal{S}$, where
   \begin{align*}
   \mathcal{S} := \{ (\bm{u}, p, \theta) : &\ \bm{u} \in L^2(0,T;D(A))\cap H^1(0,T;H), 
\\
   &\ p \in L^2(0,T;H^1(\Omega)), \ \int_\Omega p(x,t) \,dx = 0 
   \ \text{ a.e.\ in } \ \left]0,T\right[,
\\
   &\ \theta \in L^2(0,T;{D(A_N)})\cap
   H^1\left(0,T;L^2(\Omega) \right) \}.
   \end{align*}
   Recall that this is ensured when~$d = 2$ and also when~$d = 3$ and~$\|(\bm{u}_0,\theta_0)\|_{V \times H^1(\Omega)}$ is sufficiently small.
   
   {Henceforth, we will also assume the following:
\begin{itemize}
   \item[(\textbf{A0})] There exists~$R>0$ such that all couples~$(v,w) \in \mathcal{U}$ satisfy~$|v| \leq R$ and~$|w| \leq R$ a.e.\ in~$Q$.
\end{itemize}}

\begin{definition}
   The mapping~$(v,w) \in \mathcal{U} \mapsto \left(\bm{u},p,\theta\right) \in \mathcal{S}$, where~$\left(\bm{u},p,\theta\right)$ denotes the solution to~(\ref{eq:mainModel}) corresponding to the control~$(v,w)$, is called the control-to-state mapping.
\end{definition}

   The following result will be useful:

\begin{lemma} \label{lem:ModelLinearizedSystem}
   {Let~$(v^1,w^1) \in L^\infty(Q)^2$ be given, let~$(\bm{u},p,\theta) \in \mathcal{S}$ be the associated strong solution to~\eqref{eq:mainModel}.
   Then, for every~$(v^2,w^2) \in L^2(Q)^2$, there exists a {unique} weak solution~$(\bm{y},\pi,\varphi)$ to the linear system}
   \begin{equation} \label{eq:lin}
   \begin{cases}\dis
      \bm{y}_t - \nu \Delta \bm{y} +  \left( \bm{u} \cdot \nabla \right) \bm{y} + \left( \bm{y} \cdot \nabla \right) \bm{u} + \nabla \pi =\varphi \bm{g}+v^1\bm{y}+v^2\bm{u}
      &\text{ in } Q,\\ \dis
      \varphi_t - \sigma \Delta \varphi+ \bm{u} \cdot \nabla\varphi +  \bm{y}\cdot \nabla\theta = w^1 \varphi+w^2\theta
      &\text{ in } Q, \\ \dis
      \nabla \cdot \bm{y} = 0 &\text{ in } Q,\\ \dis
      \bm{y} = \bm{0}, \ \ \frac{\partial\varphi}{\partial\bm{\nu}} = 0 &\text{ on } \Sigma, \\
      \bm{y}|_{t=0} = \bm{0} \ \ \varphi|_{t=0} = 0, &
   \end{cases}
   \end{equation}
with the following regularity
   \begin{equation}\label{3.1p}
\begin{cases}
\bm{y} \in C^0\left(\left[0,T\right];H\right) \cap L^2\left(0,T;V\right),\ \ \bm{y}_t \in L^{2}\left(0,T; V^\prime\right),\\
\varphi \in C^0\left(\left[0,T\right];L^2(\Omega)\right) \cap L^2\left(0,T;H^1(\Omega)\right)
\ \ \varphi_t \in L^{2}\left(0,T; {H^1(\Omega)^\prime}\right),
\end{cases}
   \end{equation}
in the sense that, for every~$(\bm{\xi}, \eta) \in V \times H^1(\Omega)$, one has
   $$
\int_0^T \left[ \left\langle \bm{y}_t,\bm{\xi} \right\rangle_{V^\prime \times V} + \nu \left( \bm{y}, \bm{\xi} \right)_V + \left(  \left( \bm{u} \cdot \nabla \right) \bm{y} + \left(\bm{y} \cdot \nabla \right) \bm{u}, \bm{\xi} \right) \right] \,dt = \int_0^T \left( \varphi \bm{g}+v^1\bm{y}+v^2\bm{u}, \bm{\xi} \right) \,dt
$$
and
$$
\int_0^T \left[ \left\langle \varphi_t,\eta \right\rangle_{{ H^1(\Omega)^\prime \times H^1(\Omega)}} + \sigma \left( \nabla\varphi, \nabla\eta \right) + \left( \bm{u}\cdot \nabla\varphi
+ \bm{y}\cdot \nabla\theta, \eta \right) \right] \,dt = \int_0^T \left(  w^1 \varphi+w^2\theta, \eta \right) \,dt
   $$
a.e.\ in~$]0,T[$ and moreover, $\bm{y}|_{t=0} = \bm{0}$ and~$\varphi|_{t=0} = 0$.
   Furthermore, ${ (\bm{y},\varphi)}$ is bounded in the spaces in~\eqref{3.1p} by~$C\left(\|v^2\|{ _{L^2(Q)}}+\|w^2\|{_{L^2(Q)}}\right)$, where~$C>0$ depends only on the data and~{ $\|(v^1,w^1)\|_{L^\infty(Q)^2}$}.
   {Finally, there exists a unique~$\pi \in W^{-1,\infty}(0,T;L^2_0(\Omega))$ such that the first equation in~\eqref{eq:lin} holds in~$\mathcal{D}'(Q)^d$.}
\end{lemma}

   The existence and uniqueness of~${(\bm{y},\varphi)}$ and the corresponding estimates can be proved (again) by introducing a standard Galerkin approximation and deducing appropriate energy estimates.
   Once more, $\pi$ is obtained by De Rham's Lemma, as in Remark~\ref{rem:pressure}.
   
\begin{theorem} \label{thm:GateauxDerivative}
   Let~$(v,w),(\tilde{v},\tilde{w}) \in \mathcal{U}$ be given.
   For each~$\epsilon \in ]0,1[$, let us set~$(v_\epsilon,w_\epsilon) := (v + \epsilon (\tilde{v}-v),w + \epsilon(\tilde{w}-w))$ and let us denote by~$\left(\bm{u}_\epsilon,p_\epsilon,\theta_\epsilon\right)$ (resp.~$(\bm{u},p,\theta)$) the state corresponding to the control~$(v_\epsilon,w_\epsilon)$ (resp.~$(v,w)$).
   Then
   $$
\lim_{\epsilon \rightarrow {0^+}} \frac{1}{\epsilon}\left( \bm{u}_\epsilon - \bm{u}, {\theta_\epsilon - \theta} \right) = {(\bm{y},\varphi)},
   $$
where the limit is taken in
   \begin{equation} \label{eq:Space}
   \left[ L^\infty(0,T;H) \cap L^2(0,T;V) \right]\times {\left[ L^\infty(0,T;L^2(\Omega)) \cap L^2(0,T;H^1(\Omega)) \right]}
   \end{equation}
and~$(\bm{y},\pi,\varphi)$ is the solution to~\eqref{eq:lin} with~$(v^1,w^1) = (v,w)$ and~$(v^2,w^2) = (\tilde{v}-v,\tilde{w}-w)$.
\end{theorem}

\begin{proof}
   Let us introduce
   $$
\left(\bm{y}_\epsilon,\pi_\epsilon,\varphi_\epsilon\right) := \frac{1}{\epsilon}\left( \bm{u}_\epsilon - \bm{u}, p_\epsilon - p, \theta_\epsilon - \theta \right) .
   $$
   For every~$\epsilon$, the triplet~$(\bm{y}_\epsilon,\pi_\epsilon,\varphi_\epsilon)$ satisfies the system
   \begin{equation*}
   \begin{cases}
      \bm{y}_{\epsilon,t} - \nu \Delta \bm{y}_\epsilon  + \left( \bm{u}_\epsilon \cdot \nabla \right) \bm{y}_\epsilon + \left( \bm{y}_\epsilon \cdot \nabla \right) \bm{u}+ \nabla \pi_\epsilon = \varphi_\epsilon \bm{g} +v\bm{y}_\epsilon+ (\tilde{v}-v)\bm{u}_\epsilon &\text{ in } Q,\\
      \varphi_{\epsilon, t} - \sigma \Delta \varphi_\epsilon + \left( \bm{u}_\epsilon\cdot \nabla\right)\varphi_\epsilon+ \left( \bm{y}_\epsilon\cdot \nabla\right)\theta =   w\varphi_\epsilon+(\tilde{w} - w)\theta_\epsilon &\text{ in } Q, \\
      \nabla \cdot \bm{y}_\epsilon = 0 &\text{ in } Q,\\
      \dis \bm{y}_\epsilon = \bm{0} , \ \ \frac{\partial\varphi_\epsilon}{\partial\bm{\nu}} = 0 &\text{ on } \Sigma, \\
      \bm{y}_\epsilon|_{t=0} = \bm{0} , \ \ \varphi_\epsilon|_{t=0} = 0 . &
   \end{cases}
   \end{equation*}

   Consequently, {arguing as in Lemma~\ref{lem:ModelLinearizedSystem}, with~$(v^2,w^2) = (\tilde{v}-v,\tilde{w}-w) \in L^2(Q)^2$ and~$(\bm{u}_\epsilon,\theta_\epsilon)$ in the convective and source terms}, we see that
   \begin{align*}
   \begin{split}
      \sup_{\left[0,T\right]} &\left( \|\bm{y}_\epsilon(\cdot\,,t)\| + \|\varphi_\epsilon(\cdot\,,t)\|\right) + \|\bm{y}_{\epsilon t}\|_{L^2(0,T;V^\prime)} + \|\varphi_{\epsilon t}\|_{L^2(0,T;{ H^1(\Omega)^\prime})} \\
      &+ \|\bm{y}_\epsilon\|_{L^2(0,T;V)} + \|\varphi_\epsilon\|_{L^2(0,T;H^1(\Omega))} \leq C ,
   \end{split}
   \end{align*}
where~$C>0$ depends only on~{ the data, $\|(v,w)\|_{L^\infty(Q)^2}$, $\|(\tilde{v},\tilde{w})\|_{L^\infty(Q)^2}$, $\|\tilde{v}-v\|$ and~$\|\tilde{w}-w\|$, but not on~$\epsilon$.
   Indeed, $(v_\epsilon,w_\epsilon) \in \mathcal{U}$ and~$\|(v_\epsilon,w_\epsilon)\|_{L^\infty(Q)^2} \leq \max\{\|(v,w)\|_{L^\infty(Q)^2},\|(\tilde{v},\tilde{w})\|_{L^\infty(Q)^2}\}$, so that Theorem~\ref{eq:MainExistence} allows to bound~$(\bm{u}_\epsilon,\theta_\epsilon)$ uniformly in~$\epsilon$}. 

   Let us set
   $$
(\bm{q}_\epsilon,\tilde{\pi}_\epsilon,\delta_\epsilon) := (\bm{y}_\epsilon-\bm{y},\pi_\epsilon-\pi,\varphi_\epsilon-\varphi)
   $$
and let us prove that~${ (\bm{q}_\epsilon,\delta_\epsilon)}$ converges to zero in the space~\eqref{eq:Space}.
   This will suffice.

   It follows that~$(\bm{q}_\epsilon,\tilde{\pi}_\epsilon,\delta_\epsilon)$ satisfies the PDE
   \begin{equation} \label{eq:SystemForDeriv}
   \begin{cases}
      \bm{q}_{\epsilon t} - \nu \Delta \bm{q}_\epsilon + \left( \bm{u}_\epsilon \cdot \nabla \right) \bm{q}_\epsilon+ \left( \bm{q}_\epsilon \cdot \nabla \right) \bm{u}  +\epsilon\left( \bm{y}_\epsilon \cdot \nabla \right) \bm{y} + \nabla \tilde{\pi}_\epsilon = \delta_\epsilon \bm{g} +v\bm{q}_\epsilon+\epsilon(\tilde{v}-v) \bm{y}_\epsilon
      &\text{ in } Q,\\
      \delta_{\epsilon t} - \sigma \Delta \delta_\epsilon + \left( \bm{q}_\epsilon\cdot \nabla\right)\theta+ \left( \bm{u}_\epsilon\cdot \nabla\right)\delta_\epsilon+ \epsilon\left( \bm{y}_\epsilon\cdot \nabla\right)\varphi =  w\delta_\epsilon+\epsilon(\tilde{w} - w)\varphi_\epsilon &\text{ in } Q, \\
      \nabla \cdot \bm{q}_\epsilon = 0 &\text{ in } Q,\\
      \dis \bm{q}_\epsilon = \bm{0} , \ \ \frac{\partial\delta_\epsilon}{\partial{\bm{\nu}}} = 0 &\text{ on } \Sigma, \\
      \bm{q}_\epsilon|_{t=0} = \bm{0} , \ \ \delta_\epsilon|_{t=0} = 0 . &
   \end{cases}
   \end{equation}
   
   Let us multiply the first equation by~$q_\epsilon$ and the second one by~$\delta_\epsilon$ and let us integrate in space over the whole~$\Omega$.
   The following identity holds:
   \begin{align*}
   \frac{1}{2} \frac{d}{dt}(\|\bm{q}_\epsilon\|^2+\|\delta_\epsilon\|^2) &+ \nu\|\bm{q}_\epsilon\|_V^2+\sigma \|\nabla \delta_\epsilon \|^2= -\int_{\Omega} \left[\left( \bm{q}_\epsilon \cdot \nabla \right) \bm{u}\right]\cdot \bm{q}_\epsilon \,dx-\epsilon\int_{\Omega} \left[\left( \bm{y}_\epsilon \cdot \nabla \right) \bm{y}\right]\cdot \bm{q}_\epsilon \,dx\\
   &+\int_{\Omega} \delta_\epsilon \bm{g} \cdot \bm{q}_\epsilon \,dx+\int_{\Omega} v |\bm{q}_\epsilon|^2 \,dx+\epsilon\int_{\Omega} (\tilde{v}-v) \bm{y}_\epsilon \cdot \bm{q}_\epsilon \,dx-\int_{\Omega} \left[\left( \bm{q}_\epsilon\cdot \nabla\right)\theta\right]\delta_\epsilon \,dx\\
   &-\epsilon\int_{\Omega} \left[\left( \bm{y}_\epsilon\cdot \nabla\right)\varphi\right]\delta_\epsilon \,dx+\int_{\Omega} w |\delta_\epsilon|^2 \,dx+ \epsilon\int_{\Omega} (\tilde{w} - w)\varphi_\epsilon\delta_\epsilon \,dx .
   \end{align*}
   
   After some tedious but elementary work, the right-hand side can be bounded and the following inequality is found:
   \begin{align}\label{3.14}
   \begin{split}
      \frac{1}{2}  \frac{d}{dt}(\|\bm{q}_\epsilon\|^2 &+ \|\delta_\epsilon\|^2) + \frac{\nu}{2}\|\bm{q}_\epsilon\|_V^2+\frac{\sigma}{2} \|\nabla \delta_\epsilon \|^2  \\
      &\leq C \, h_\epsilon(t)\big(\|\bm{q}_\epsilon\|^2+\|\delta_\epsilon\|^2\big) + \epsilon^2\big(\|\tilde{v}-v\|^2+\|\tilde{w}-w\|^2+\| \bm{y}\|_{V}^2+\|\nabla \varphi\|^2\big),
   \end{split}
   \end{align}
where
   $$
h_\epsilon(t) := 1+\| \bm{u}\|_V^4+\| \bm{y}_\epsilon\|_V^4+\|\nabla \varphi_\epsilon\|^4+\|\nabla\theta\|^4+\|\bm{g}\|_{L^\infty(Q)^d}+\|v\|_{L^\infty(Q)}+\|w\|_{L^\infty(Q)} .
   $$
   { Here, all the norms in~\eqref{3.14} are evaluated at time~$t$.}
   
   Note that~$h_\epsilon \in L^1(0,T)$.
   Integrating~\eqref{3.14} in~$(0,t)$ and using then Gronwall's Lemma, we see that
   \begin{align} \label{eq:ConcludingEstDerivative}
   \begin{split}
      &\sup_{\left[0,T\right]}  \left(\|\bm{q}_\epsilon(\cdot\,,t)\|^2 
      + \|\delta_\epsilon(\cdot\,,t)\|^2 \right) 
      + \|\bm{q}_\epsilon\|_{L^2\left(0,T;V\right)}^2 + \|\delta_\epsilon\|_{L^2(0,T;{H^1(\Omega)})}^2 \\
      &\qquad\leq C\epsilon^2K_\epsilon e^{K_\epsilon}\left( \|\tilde{v}-v\|{ _{L^2(Q)}^2} + \|\tilde{w}-w\|{_{L^2(Q)}^2}+\| \bm{y}\|_{L^2(0,T;V)}^2+\|\nabla \varphi\|_{L^2(Q)^d}^2 \right),
   \end{split}
   \end{align}
where 
   $$
K_\epsilon := \int_0^T h_\epsilon(t) \,dt.
   $$

   Since the~$K_\epsilon$ are uniformly bounded, we finally obtain that
   $$
\lim_{\epsilon \rightarrow {0^+}} {(\bm{q}_\epsilon, \delta_\epsilon) = (0,0)} \ \text{ in the space~\eqref{eq:Space}.}
   $$

   This ends the proof.
\end{proof}

{
\begin{remark} \label{rem:pressureDerivative}
   {\rm In~\eqref{eq:ConcludingEstDerivative} we get an estimate of~$\bm{q}_{\epsilon t}$ in~$L^2(0,T;V')$ but not in~$L^2(0,T;H^{-1}(\Omega)^d)$ and therefore we have no control of the associated pressure~$\tilde{\pi}_\epsilon$ in~$L^2(Q)$.
   It converges in a weaker sense.
   Indeed, arguing as in Remark~\ref{rem:pressure}, i.e.~integrating in time the first equation in~\eqref{eq:SystemForDeriv} and applying De Rham's Lemma to the resulting Hilbert-valued distribution, that belongs to~$C^0([0,T];H^{-1}(\Omega)^d)$, we find that there exists~$\tilde{P}_\epsilon \in C^0([0,T];L^2_0(\Omega))$ with~$\tilde{\pi}_\epsilon = \tilde{P}_{\epsilon,t}$ and
   $$
\|\tilde{P}_\epsilon\|_{L^\infty(0,T;L^2(\Omega))} \leq C\left( \|\bm{q}_\epsilon\|_{L^\infty(0,T;H)} + \|\bm{q}_\epsilon\|_{L^2(0,T;V)} + \|\delta_\epsilon\|_{L^2(Q)} + \epsilon \right),
   $$
   where~$C$ depends on the (uniform) bounds of~$(\bm{u}_\epsilon,\theta_\epsilon)$, $(\bm{y}_\epsilon,\varphi_\epsilon)$ and~$(\bm{y},\varphi)$.
   Consequently, $(p_\epsilon - p)/\epsilon \to \pi$ in~$W^{-1,\infty}(0,T;L^2_0(\Omega))$ as~$\epsilon \to 0$.
}\end{remark}
}

\begin{corollary}
   With the notation of~Theorem~\ref{thm:GateauxDerivative}, we have
   $$
\lim_{\epsilon \rightarrow {0^+}} \left( \bm{u}_\epsilon,{ \theta_\epsilon} \right) = { (\bm{u},\theta)},
   $$
where the limit is taken in the space~\eqref{eq:Space}.
\end{corollary}

   The adjoint system relative to~(\ref{eq:lin}) will be of major importance in characterizing Pareto equilibria in~Section~\ref{sec:quasiPareto}.
   It is introduced and analyzed in the sequel.

\begin{lemma} \label{lem:weakSolnAdj}
   { Let~$(v,w) \in L^\infty(Q)^2$ be such that the associated~\eqref{eq:mainModel} possesses a strong solution~$(\bm{u},p,\theta) \in \mathcal{S}$ and let~$(\bm{z}^T,\psi^T)$ be given in~$L^2(\Omega)^d \times L^2(\Omega)$.
   Then} there exists a weak solution~$(\bm{z},\Pi,\psi)$ to
   \begin{equation} \label{eq:adjoint}
   \begin{cases}
      -\bm{z}_t - \nu \Delta \bm{z}-\left( \bm{u}\cdot \nabla\right)\bm{z} + \left(\nabla \bm{u}  \right)^\intercal \bm{z}  + \nabla \Pi =v\bm{z}-\psi\nabla\theta &\text{ in } Q,\\
      -\psi_t - \sigma \Delta \psi - \bm{u}\cdot \nabla\psi =w\psi +\bm{g}\cdot\bm{z} 
      &\text{ in } Q, \\
      \nabla \cdot \bm{z} = 0 &\text{ in } Q,\\ \dis
      \bm{z} = \bm{0} , \ \ \frac{\partial\psi}{\partial\bm{\nu}} = 0 &\text{ on } \Sigma, \\
      \bm{z}|_{t=T} = { P_H\bm{z}^T} , \ \  \psi|_{t=T} = \psi^T , & 
   \end{cases}
   \end{equation}
with
   $$
\begin{cases}
\bm{z} \in C^0\left(\left[0,T\right];H\right) \cap L^2\left(0,T;V\right),\ \ \bm{z}_t \in L^{2}\left(0,T; V^\prime\right),
\\ \noalign{\smallskip}
\psi \in C^0\left(\left[0,T\right];L^2(\Omega)\right) \cap L^2\left(0,T;H^1(\Omega)\right), \ \ \psi_t \in L^{2}\left(0,T; {H^1(\Omega)^\prime}\right)
\end{cases}
   $$ 
and for any~$\bm{\xi}  \in L^\infty(0,T;H)\cap L^2(0,T,V)$ and any~$\eta \in L^\infty(0,T;L^2(\Omega)) \cap L^2(0,T,H^1(\Omega))$, one has
   \begin{equation} \label{eq:weakadj-a}
   \int_0^T \left\{ -\langle \bm{z}_t,\bm{\xi} \rangle_{V^\prime\times V}+ \nu \left(\bm{z},\bm{\xi} \right)_V + \left(\bm{u}\nabla \bm{\xi} , \bm{z} \right)  + \left((\nabla \bm{u})^\intercal \bm{z} , \bm{\xi}  \right) -\left(v\bm{z},\bm{\xi} \right)+\left(\psi \nabla \theta,\bm{\xi} \right)\right\} \,dt = 0,
   \end{equation}
   \begin{equation} \label{eq:weakadj-b}
   \int_0^T \left\{ -\langle\psi_t, \eta \rangle_{H^{1}(\Omega)^\prime\times H^{1}(\Omega)} + \sigma\left(\nabla \psi, \nabla \eta \right) + \left( \bm{u} \cdot\nabla \eta, \psi \right) - \left( w \psi, \eta \right)-\left( \bm{g}\bm{z}, \eta \right) \right\} \,dt = 0
   \end{equation}
and also
   \begin{equation} \label{eq:weakadj-c}
   \bm{z}|_{t=T} = {P_H\bm{z}^T},\ \ \psi|_{t=T} = \psi^T .
   \end{equation}
   Moreover, the following estimate holds:
   \begin{align*}
   \sup_{\left[0,T\right]} &\left(\|\bm{z}(\cdot\,,t)\| + \|\psi(\cdot\,,t)\| \right) + \|\bm{z}\|_{L^2\left(0,T;V\right)} + \|\bm{z}_t\|_{L^2\left(0,T;V^\prime\right)} \\
   &+ \|\psi\|_{L^2(0,T;H^1(\Omega))}+\|\psi_t\|_{L^2(0,T;{ H^1(\Omega)^\prime})}
   \\ \noalign{\medskip}
   &\leq  C\left({ \|P_H\bm{z}^T\|} + \|\psi^T\| \right) { \leq  C\left(\|\bm{z}^T\| + \|\psi^T\| \right)},
   \end{align*}
   {Here, $C > 0$ depends only on the data and~$\|(v,w)\|_{L^\infty(Q)^2}$.
   Finally, there exists a unique~$\Pi \in W^{-1,\infty}(0,T;L^2_0(\Omega))$ such that the first equation in~\eqref{eq:adjoint} holds in~$\mathcal{D}'(Q)^d$.}
\end{lemma}

   Again, the proof follows standard arguments.

{ 
   Since the test functions~$\bm{\xi}$ in~\eqref{eq:weakadj-a} are divergence-free, the adjoint system ``only sees'' the component~$P_H\bm{z}^T$ of~$\bm{z}^T$; for~$\bm{z}^T \in H$, one simply has~$\bm{z}(\cdot\,,T) = \bm{z}^T$.
   
   In Sections~\ref{sec:quasiPareto} and~\ref{sec:NE}, the terminal data will be of the form~$\alpha(\bm{u}(\cdot\,,T)-\bm{u}^T)\mathbf{1}_\omega$ and in general, will not belong to~$H$.
}

{
   The following continuity property of the control-to-state mapping will be used in Sections~\ref{sec:quasiPareto} and~\ref{sec:NE}.

\begin{lemma} \label{lem:weakStrongCont}
   Let~$R^\prime > 0$ be given and let the~$(v^n,w^n) \in L^\infty(Q)^2$ satisfy~$|v^n| \leq R^\prime$ and~$|w^n| \leq R^\prime$ a.e.\ in~$Q$ and~$(v^n,w^n) \to (v,w)$ weakly in~$L^2(Q)^2$.
   Assume that, for every~$n$, the corresponding system~\eqref{eq:mainModel} admits a strong solution~$(\bm{u}^n,p^n,\theta^n)$ in~$\mathcal{S}$;
   also, assume that this is the case for~$(v,w)$ and let us denote by~$(\bm{u},p,\theta)$ the associated state.
   Then
   $$
\bm{u}^n \to \bm{u} \ \text{ in } \ C^0([0,T];H) \cap L^2(0,T;V)
\ \ \text{ and } \ \
\theta^n \to \theta \ \text{ in } \ C^0([0,T];L^2(\Omega)) \cap L^2(0,T;H^1(\Omega)) .
   $$
   If, moreover, $(\bm{z}^{T,n},\psi^{T,n}) \to (\bm{z}^T,\psi^T)$ in~$L^2(\Omega)^d \times L^2(\Omega)$ and~$(\bm{z}^n,\Pi^n,\psi^n)$ and~$(\bm{z},\Pi,\psi)$ denote the solutions to~\eqref{eq:adjoint} corresponding to~$(v^n,w^n)$ and~$(v,w)$ with these terminal data, then~$\bm{z}^n \to \bm{z}$ in~$L^2(Q)^d$ and~$\psi^n \to \psi$ in~$L^2(Q)$.
\end{lemma}

\begin{proof}
   One has~$|v| \leq R^\prime$ and~$|w| \leq R^\prime$ a.e.\ in~$Q$ and~$(v^n,w^n) \to (v,w)$ weakly-$*$ in~$L^\infty(Q)^2$.
   By~\eqref{eq:aprioriStrong}, the constants in Theorem~\ref{eq:MainExistence} depend on the controls only through their norms in~$L^\infty(Q)$, whence the~$\bm{u}^n$ are uniformly bounded in~$L^\infty(0,T;V) \cap L^2(0,T;D(A)) \cap H^1(0,T;H)$ and the~$\theta^n$ are uniformly bounded in~$L^\infty(0,T;H^1(\Omega)) \cap L^2(0,T;D(A_N)) \cap H^1(0,T;L^2(\Omega))$.
   
   It follows from the compactness results in~\cite[Cor.~4 and~Cor.~8]{simon1987compact} that, at least a subsequence, the~$(\bm{u}^n,\theta^n)$ converge to some~$(\hat{\bm{u}},\hat{\theta})$ strongly in~$(C^0([0,T];H) \cap L^2(0,T;V)) \times (C^0([0,T];L^2(\Omega)) \cap L^2(0,T;H^1(\Omega)))$.

   We can take limits in the weak formulation.
   The unique terms deserving comments are~$v^n\bm{u}^n$ and~$w^n\theta^n$: for every~$\bm{\xi} \in L^2(Q)^d$,
   $$
\jjnt_Q v^n \bm{u}^n \cdot \bm{\xi} \,dx\,dt
= \jjnt_Q v^n (\bm{u}^n - \hat{\bm{u}}) \cdot \bm{\xi} \,dx\,dt + \jjnt_Q v^n\, \hat{\bm{u}} \cdot \bm{\xi} \,dx\,dt ,
   $$
   where the first integral is bounded by~$R^\prime\|\bm{u}^n - \hat{\bm{u}}\|_{L^2(Q)^d}\|\bm{\xi}\|_{L^2(Q)^d} \to 0$ and the second one converges to~$\iint_Q v\, \hat{\bm{u}} \cdot \bm{\xi}$, since~$\hat{\bm{u}}\cdot\bm{\xi} \in L^1(Q)$;
   the term~$w^n\theta^n$ is handled in the same way.
   
   The convective terms can be treated as usual, thanks to the strong convergence in~$L^2(0,T;V) \times L^2(0,T;H^1(\Omega))$.
   Hence, $(\hat{\bm{u}},\hat{\theta})$ is a strong solution associated with~$(v,w)$ and by uniqueness, $(\hat{\bm{u}},\hat{\theta}) = (\bm{u},\theta)$.
   Since every subsequence of~$\{(\bm{u}^n,\theta^n)\}$ possesses a further subsequence converging to the same limit, the whole sequence converges.

   For the adjoint states, Lemma~\ref{lem:weakSolnAdj} provides uniform bounds, since~$(\bm{z}^{T,n},\psi^{T,n})$ is uniformly bounded in~$L^2(\Omega)^d \times L^2(\Omega)$;
   Aubin--Lions' Lemma gives strong convergence in~$L^2(Q)^d \times L^2(Q)$ of a subsequence and the limit is identified in~\eqref{eq:weakadj-a}--\eqref{eq:weakadj-c} exactly as above, using now the strong convergence of~$(\bm{u}^n,\theta^n)$.
\end{proof}
}

   We end this section by showing that the control-to-state mapping is in fact of class~$C^\infty$ as a mapping on a set in~$L^\infty(Q)^2$.
   This will provide a second order derivative of the state with respect to the control and later, second derivatives of the cost functionals.

   Let us introduce the Hilbert spaces
   \begin{equation} \label{eq:SpacesIFT}
\begin{cases}
\mathcal{W} := \left[ L^2(0,T;D(A)) \cap H^1(0,T;H) \right] \times \left[ L^2(0,T;D(A_N)) \cap H^1\left(0,T;L^2(\Omega)\right) \right], \\
\mathcal{Z} := L^2(0,T;H) \times L^2(Q) \times V \times H^1(\Omega) ,
\end{cases}
   \end{equation}
endowed with their natural norms.
   Recall that~$\mathcal{W} \hookrightarrow C^0([0,T];V) \times C^0([0,T];H^1(\Omega))$ and note that~$(\bm{u},\theta) \in \mathcal{W}$ whenever~$(\bm{u},p,\theta) \in \mathcal{S}$.

   The following result is the strong counterpart of Lemma~\ref{lem:ModelLinearizedSystem}:

\begin{lemma} \label{lem:isoLin}
   Let~$(v,w) \in L^\infty(Q)^2$ be such that~\eqref{eq:mainModel} admits a strong solution~$(\bm{u},p,\theta) \in \mathcal{S}$.
   Then, for every~$(\bm{f}_1,f_2,\bm{y}^0,\varphi^0) \in \mathcal{Z}$, there exists exactly one couple~$(\bm{y},\varphi) \in \mathcal{W}$ satisfying
   \begin{equation} \label{eq:linGeneral}
   \begin{cases}\dis
      \bm{y}_t - \nu \Delta \bm{y} +  \left( \bm{u} \cdot \nabla \right) \bm{y} + \left( \bm{y} \cdot \nabla \right) \bm{u} + \nabla \pi = \varphi \bm{g}+v\bm{y}+\bm{f}_1
      &\text{ in } Q,\\ \dis
      \varphi_t - \sigma \Delta \varphi+ \bm{u} \cdot \nabla\varphi +  \bm{y}\cdot \nabla\theta = w \varphi+f_2
      &\text{ in } Q, \\ \dis
      \nabla \cdot \bm{y} = 0 &\text{ in } Q,\\ \dis
      \bm{y} = \bm{0}, \ \ \frac{\partial\varphi}{\partial\bm{\nu}} = 0 &\text{ on } \Sigma, \\
      \bm{y}|_{t=0} = \bm{y}^0 , \ \ \varphi|_{t=0} = \varphi^0 , &
   \end{cases}
   \end{equation}
for some~$\pi \in L^2(0,T;H^1(\Omega) \cap L^2_0(\Omega))$ and one has
   $$
\|(\bm{y},\varphi)\|_{\mathcal{W}} \leq C \left\| (\bm{f}_1,f_2,\bm{y}^0,\varphi^0) \right\|_{\mathcal{Z}} ,
   $$
where~$C>0$ depends only on the data~$\|(v,w)\|_{L^\infty(Q)^2}$.
   In other words, the linear mapping~$(\bm{y},\varphi) \in \mathcal{W} \mapsto (\bm{f}_1,f_2,\bm{y}^0,\varphi^0) \in \mathcal{Z}$ determined by~\eqref{eq:linGeneral} is an isomorphism.
\end{lemma}

   { The proof follows the same ideas than the proof of Lemma~\ref{lem:ModelLinearizedSystem}:
   it relies on a Galerkin approximation strategy with suitable choices of the test functions, namely~$(\bm{y}^m,\varphi^m)$, $(A\bm{y}^m,-\Delta\varphi^m)$ and~$(\bm{y}^m_t,\varphi^m_t)$, that furnish the necessary a priori estimates;
   everything works, thanks to the facts that~$\bm{u} \in L^\infty(0,T;V) \cap L^2(0,T;D(A))$, $\theta \in L^\infty(0,T;H^1(\Omega)) \cap L^2(0,T;H^2(\Omega))$ and~$H^2(\Omega) \hookrightarrow L^\infty(\Omega)$, true for~$d \leq 3$.
   Uniqueness follows from the same estimates.
   The last assertion is then a direct consequence of the {\it Open Mapping Theorem.}

   Let us denote by~$\mathcal{A}$ the set of controls for which the state is a strong solution:
   $$
\mathcal{A} := \left\{ (v,w) \in L^\infty(Q)^2 : \eqref{eq:mainModel} \ \text{ admits a strong solution } \ (\bm{u},p,\theta) \in \mathcal{S} \right\}.
   $$
   With this notation, the assumption of this section reads~$\mathcal{U} \subset \mathcal{A}$.

\begin{theorem} \label{thm:IFT}
   The set~$\mathcal{A}$ is open in~$L^\infty(Q)^2$ and the mapping
   $$
G : (v,w) \in \mathcal{A} \mapsto (\bm{u},\theta) \in \mathcal{W} ,
   $$
where~$(\bm{u},p,\theta)$ is the strong solution to~\eqref{eq:mainModel} associated with~$(v,w)$, is of class~$C^\infty$.
   Moreover, for every~$(v,w) \in \mathcal{A}$ and every~$(\delta v,\delta w) \in L^\infty(Q)^2$, one has
   $$
G^\prime(v,w)(\delta v,\delta w) = (\bm{y},\varphi)
\quad \text{and} \quad
G^{\prime\prime}(v,w)\left[ (\delta v,\delta w),(\delta v,\delta w) \right] = (\bm{Y},\Theta) ,
   $$
where~$(\bm{y},\pi,\varphi)$ is the solution to~\eqref{eq:lin} corresponding to~$(v^1,w^1) = (v,w)$ and~$(v^2,w^2) = (\delta v,\delta w)$ and~$(\bm{Y},q,\Theta)$ is the solution to
   \begin{equation} \label{eq:secondOrderState}
   \begin{cases}\dis
      \bm{Y}_t - \nu \Delta \bm{Y} +  \left( \bm{u} \cdot \nabla \right) \bm{Y} + \left( \bm{Y} \cdot \nabla \right) \bm{u} + \nabla q
      = \Theta \bm{g}+v\bm{Y} + 2\left[ \delta v\, \bm{y} - \left( \bm{y}\cdot\nabla \right)\bm{y} \right]
      &\text{ in } Q,\\ \dis
      \Theta_t - \sigma \Delta \Theta+ \bm{u} \cdot \nabla\Theta +  \bm{Y}\cdot \nabla\theta
      = w \Theta + 2\left[ \delta w\, \varphi - \bm{y}\cdot\nabla\varphi \right]
      &\text{ in } Q, \\ \dis
      \nabla \cdot \bm{Y} = 0 &\text{ in } Q,\\ \dis
      \bm{Y} = \bm{0}, \ \ \frac{\partial\Theta}{\partial\bm{\nu}} = 0 &\text{ on } \Sigma, \\
      \bm{Y}|_{t=0} = \bm{0} , \ \ \Theta|_{t=0} = 0 . &
   \end{cases}
   \end{equation}
\end{theorem}

\begin{proof}
   We follow the argument in~\cite[Cor.~2.3]{casas2016analysis}; see also~\cite{casas2026boundary} for bilinear controls.
   Let us introduce the mapping
   $$
\mathcal{F} : \mathcal{W} \times L^\infty(Q)^2 \longrightarrow \mathcal{Z} , \quad
\mathcal{F}\left( (\bm{u},\theta),(v,w) \right) :=
\begin{pmatrix}
\bm{u}_t + P_H\left[ -\nu\Delta\bm{u} + (\bm{u}\cdot\nabla)\bm{u} - \theta\bm{g} - v\bm{u} \right] \\
\theta_t - \sigma\Delta\theta + \bm{u}\cdot\nabla\theta - w\theta \\
\bm{u}|_{t=0} - \bm{u}_0 \\
\theta|_{t=0} - \theta_0
\end{pmatrix} .
   $$
   The mapping~$\mathcal{F}$ is well defined and is a polynomial of degree~$2$;
   indeed, it is easy to check that all the terms correspond to bounded linear or bilinear mappings on the corresponding spaces.
   Consequently, $\mathcal{F}$ is of class~$C^\infty$, with~$\mathcal{F}^{\prime\prime\prime} \equiv 0$.

   By definition, $(v,w) \in \mathcal{A}$ if and only if~$\mathcal{F}\left( (\bm{u},\theta),(v,w) \right) = 0$ for some~$(\bm{u},\theta) \in \mathcal{W}$.
   On the other hand the partial derivative
   $$
\frac{\partial\mathcal{F}}{\partial(\bm{u},\theta)}\left( (\bm{u},\theta),(v,w) \right)(\bm{y},\varphi)
=
\begin{pmatrix}
\bm{y}_t + P_H\left[ -\nu\Delta\bm{y} + (\bm{u}\cdot\nabla)\bm{y} + (\bm{y}\cdot\nabla)\bm{u} - \varphi\bm{g} - v\bm{y} \right] \\
\varphi_t - \sigma\Delta\varphi + \bm{u}\cdot\nabla\varphi + \bm{y}\cdot\nabla\theta - w\varphi \\
\bm{y}|_{t=0} \\
\varphi|_{t=0}
\end{pmatrix}
   $$
is, by Lemma~\ref{lem:isoLin}, an isomorphism from~$\mathcal{W}$ onto~$\mathcal{Z}$.

   The Implicit Function Theorem thus applies at every point~$\left( G(v,w),(v,w) \right)$ with~$(v,w) \in \mathcal{A}$.
   That is to say, there exist a neighborhood of~$(v,w)$ in~$L^\infty(Q)^2$, contained in~$\mathcal{A}$, and a mapping of class~$C^\infty$ therein which coincides with~$G$.
   Hence, $\mathcal{A}$ is open and~$G \in C^\infty(\mathcal{A};\mathcal{W})$.

   Finally, differentiating the identity~$\mathcal{F}(G(v,w),(v,w)) = 0$ once in the direction~$(\delta v,\delta w)$, we get~\eqref{eq:lin} with~$(v^2,w^2) = (\delta v,\delta w)$;
   differentiating twice and using that the only quadratic terms of~$\mathcal{F}$ in the state are~$(\bm{u}\cdot\nabla)\bm{u}$ and~$\bm{u}\cdot\nabla\theta$, while the terms~$v\bm{u}$ and~$w\theta$ are bilinear in (state, control), we obtain~\eqref{eq:secondOrderState}.
   The pressures~$\pi$ and~$q$ are recovered as in Lemma~\ref{lem:isoLin}.
\end{proof}

\begin{remark} \label{rem:twoNorms}
   {\rm Theorem~\ref{thm:IFT} provides differentiability with respect to the~$L^\infty$ norm of the control, and it does not supersede Lemma~\ref{lem:ModelLinearizedSystem}:
   the latter shows that, in addition, $G^\prime(v,w)$ maps~$L^2(Q)^2$ continuously into~$C^0([0,T];H) \times C^0([0,T];L^2(\Omega))$, with values also in~$L^2(0,T;V) \times L^2(0,T;H^1(\Omega))$.
   This is the usual two-norm situation in the analysis of bilinear control problems.
}\end{remark}

}

\section{The multi-objective single player model} \label{sec:quasiPareto}

   This section deals with a multi-objective control problem for~\eqref{eq:mainModel}, focused on Pareto equilibria.
   Recall that a Pareto equilibrium is a control with the property that no associated objective can be improved without worsening another one.
   
   It will be seen that, under certain assumptions, Pareto equilibria exist.
   We will also show that they can be characterized by first and second order optimality conditions and an appropriate fixed-point equation~\eqref{eq:FixedPointEqnPareto}.
   
   In the sequel, for any positive integer~$N$, the symbol~$\mathcal{N}$ will stand for the finite set~$\{1, \dots, N\}$.
   { Recall that~$\mathcal{U}$ is convex and also that, under the general assumptions in~Section~\ref{sec:ControlToState}, the state is well defined for every~$(v,w) \in \mathcal{U}$.}

\begin{definition} \label{def:Pareto}
   Given the performance criteria~$J_i: \mathcal{U} \rightarrow \mathbb{R}$ for~$i=1,\dots, N$, it will be said that~$(v^*,w^*) \in \mathcal{U}$ is a Pareto equilibrium for~{ these criteria} if there is no other~$(v,w) \in \mathcal{U}$ with the following properties:
   
\begin{itemize}
   \item[(i)]  For all~$i \in \mathcal{N}$, $J_i(v,w) \leq J_i(v^*,w^*)$.
   \item[(ii)] For some~$i \in \mathcal{N}$, strict inequality holds in~(i).
\end{itemize}
\end{definition}

   { For any~$F : \mathcal{U} \rightarrow \mathbb{R}$ and~$(v,w), (\tilde{v},\tilde{w}) \in \mathcal{U}$, we set
   \begin{equation} \label{eq:GateauxDerivative}
   \left\langle F^\prime(v,w), (\tilde{v}-v,\tilde{w}-w)\right\rangle := \lim_{\epsilon \rightarrow 0^+}\frac{F\left(v+\epsilon(\tilde{v}-v), w+\epsilon(\tilde{w}-w)\right) - F(v,w)}{\epsilon}
   \end{equation}
whenever this limit exists (it is one-sided since, $\mathcal{U}$ being convex, the quotient makes sense for~$\epsilon \in \left]0,1\right]$, but not necessarily for~$\epsilon < 0$);
   $F$ is said to be G\^ateaux-differentiable at~$(v,w)$ if for every~$(\tilde{v},\tilde{w}) \in \mathcal{U}$ this limit exists and is equal to~$\left( F^\prime(v,w), (\tilde{v}-v,\tilde{w}-w) \right)_{L^2(Q)^2}$ for some~$F^\prime(v,w) \in L^2(Q)^2$.}

   { The following well known results on Pareto equilibrium will be used:}

\begin{lemma} \label{lem:ParetoSufficient}
   Let the~$J_i: \mathcal{U} \rightarrow \mathbb{R}$ be given for~$i = 1, \dots, N${, let~$\lambda_1, \dots, \lambda_N > 0$ satisfy~$\lambda_1 + \cdots + \lambda_N = 1$ and set~$J := \sum_{i=1}^N\lambda_i J_i$.}
   \begin{itemize}
\item[]{\textit{(a)} If the control~$(v^*,w^*) \in \mathcal{U}$ satisfies
   $$
(v^*,w^*) \in \argmin_{(v,w) \in \mathcal{U}} \left(\sum_{i=1}^N\lambda_i J_i(v,w) \right),
   $$
then~$(v^*,w^*)$ is a Pareto equilibrium for these criteria.}
   \item[] {\textit{(b)} Assume that~$J$ is G\^ateaux-differentiable at~$(v^*,w^*) \in \mathcal{U}$.
   If~$(v^*,w^*)$ minimizes~$J$ on~$\mathcal{U}$, then}
   \begin{equation}\label{charact-P}
\left\langle J^\prime(v^*,w^*),(v-v^*,w-w^*) \right\rangle \geq 0 \quad \forall(v,w) \in \mathcal{U}{ .}
   \end{equation}
   { If, in addition, $J$ is convex on~$\mathcal{U}$, the converse holds: any~$(v^*,w^*) \in \mathcal{U}$ satisfying~\eqref{charact-P} minimizes~$J$ on~$\mathcal{U}$ and consequently,} is a Pareto equilibrium.
    \end{itemize}
\end{lemma}

   { Part~\textit{(a)} of the next lemma is the classical scalarization result for convex criteria, see~\cite[Theorems~2.11 and~5.4]{jahn2009vector} and~\cite[Theorem~2]{alvarez2010multi}; part~\textit{(b)} requires no convexity and is crucial for the functionals considered below.}

\begin{lemma} \label{lem:ParetoNecessary}
   Let the functionals~$J_i : \mathcal{U} \rightarrow \mathbb{R}$ { be given for~$i = 1, \dots, N$ and let~$(v^*,w^*) \in \mathcal{U}$ be a Pareto equilibrium for these criteria.}
   \begin{itemize}
\item[]{ \textit{(a)} If the~$J_i$ are convex, then~$(v^*,w^*)$ minimizes}~$\sum_{i=1}^N \lambda_i J_i$ {on~$\mathcal{U}$} for some~$\lambda_1,...,\lambda_N \geq 0$ satisfying~$\sum_{i=1}^N \lambda_i = 1$.

\item[]{\textit{(b)} If the~$J_i$ are G\^ateaux-differentiable at~$(v^*,w^*)$, then there exist~$\lambda_1,...,\lambda_N \geq 0$ with~$\sum_{i=1}^N \lambda_i = 1$ such that
   \begin{equation} \label{eq:ParetoNecessary}
\sum_{i=1}^N \lambda_i \left\langle J_i^\prime(v^*,w^*),(v-v^*,w-w^*) \right\rangle \geq 0 \quad \forall(v,w) \in \mathcal{U}.
   \end{equation}
}
\end{itemize}
\end{lemma}

   Motivated by the previous result, we introduce the concept of Pareto quasi-equilibria:

\begin{definition} \label{def:quasiPareto}
   Let the~$J_i : \mathcal{U} \rightarrow \mathbb{R}$ be given.
   It will be said that~$(v^*,w^*) {\in \mathcal{U}}$ is an associated Pareto quasi-equilibrium {(with weights~$\lambda_1, \dots, \lambda_N$)} if there exists a convex combination
   $$
J = \sum_{i=1}^N \lambda_i J_i {, \quad \text{with} \ \ \lambda_1, \dots, \lambda_N \geq 0 \ \ \text{and} \ \ \sum_{i=1}^N \lambda_i = 1,}
   $$
such that the G\^ateaux derivative of~$J$ at~$(v^*,w^*)$ exists and the inequalities
   $$
\left\langle J^\prime(v^*,w^*),(\tilde{v}-v^*,\tilde{w}-w^*)\right\rangle \geq 0
   $$
hold for all~$(\tilde{v},\tilde{w}) \in \mathcal{U}$.
\end{definition}

   {By Lemma~\ref{lem:ParetoNecessary}~\textit{(b)}, if the~$J_i$ are G\^ateaux-differentiable, any Pareto equilibrium is a Pareto quasi-equilibrium (no convexity is needed); conversely, by Lemma~\ref{lem:ParetoSufficient}~\textit{(b)}, a Pareto quasi-equilibrium with positive weights is a Pareto equilibrium whenever~$\sum_{i=1}^N \lambda_i J_i$ is convex.}

   In this paper, we will focus on the following functionals:
   \begin{align} \label{eq:PerfCrit1}
   \begin{split}
         J_1(v,w) := \frac{\alpha}{2}\int_{\omega}|\bm{u}(x,T) - \bm{u}^T(x)|^2 \, dx +\frac{\kappa}{2}\jjnt_Q |v(x,t)|^2 \,dx\,dt
   \end{split}
   \end{align}
and 
   \begin{align} \label{eq:PerfCrit2}
   \begin{split}
         J_2(v,w) := \frac{\beta}{2}\int_{\omega} |\theta(x,T) - \theta^T(x)|^2 \, dx + \frac{\mu}{2}\jjnt_Q |w(x,t)|^2 \,dx\,dt,
   \end{split}
   \end{align}
where~$\bm{u}^T \in L^2(\Omega)^d$, $\theta^T \in L^2(\Omega)$, $\alpha, \beta, \kappa,\mu > 0$ and~$\omega \subset \Omega$ is a non-empty open {set.
   In particular, $\bm{u}^T$ is not assumed to be divergence-free.}

{
\begin{theorem} \label{thm:existPareto}
   For every~$\lambda \in \left[0,1\right]$, the functional~$J := \lambda J_1 + (1-\lambda)J_2$ attains its minimum in~$\mathcal{U}$.
   Moreover, if~$\lambda \in \left]0,1\right[$, every minimizer of~$J$ in~$\mathcal{U}$ is a Pareto equilibrium for~$\{J_1,J_2\}$; in particular, Pareto equilibria exist.
\end{theorem}

\begin{proof}
   Let~$\{(v^n,w^n)\} \subset \mathcal{U}$ be a minimizing sequence for~$J$ and let us denote by~$(\bm{u}^n,p^n,\theta^n)$ the associated states.
   
   By~(\textbf{A0}), the $(v^n,w^n)$ are uniformly bounded in~$L^\infty(Q)^2$, so that after extracting a subsequence it can be assumed that~$(v^n,w^n) \to (v^*,w^*)$ weakly-$*$ in~$L^\infty(Q)^2$ with~$(v^*,w^*) \in \mathcal{U}$.
   
   Let~$(\bm{u}^*,p^*,\theta^*)$ be the state associated with~$(v^*,w^*)$.
   By Lemma~\ref{lem:weakStrongCont} applied with~$R^\prime = R$, $\bm{u}^n(\cdot\,,T) \to \bm{u}^*(\cdot\,,T)$ in~$H$ and~$\theta^n(\cdot\,,T) \to \theta^*(\cdot\,,T)$ in~$L^2(\Omega)$, whence
   $$
\int_\omega |\bm{u}^*(x,T) - \bm{u}^T(x)|^2 dx = \lim_{n} \int_\omega |\bm{u}^n(x,T) - \bm{u}^T(x)|^2 dx
   $$
   and similarly for the terms involving~$\theta$.
   
   On the other hand the~$L^2$~norm is weakly lower semicontinuous, so that
   $$
J(v^*,w^*) \leq \liminf_{n} J(v^n,w^n) = \inf_{\mathcal{U}} J
   $$
   and~$(v^*,w^*)$ is a minimizer.
   The final assertion in the statement is a consequence of Lemma~\ref{lem:ParetoSufficient}~\textit{(a)}, applied with~$\lambda_1 = \lambda$ and~$\lambda_2 = 1-\lambda$.
\end{proof}
}

\begin{lemma} \label{lem:1stDerivOfFunctional}
   Let us set~$J:= \lambda J_1 + (1-\lambda)J_2$, with~$\lambda \in [0,1]$.
   Then, for any~$(v,w), (\tilde{v},\tilde{w}) \in \mathcal{U}$, $J$ possesses a G\^ateaux derivative at~$(v,w)$ in the direction~$(\tilde{v}-v, \tilde{w} - w)$ {(in the sense of~\eqref{eq:GateauxDerivative})}.
   It is given by
   \begin{equation} \label{eq:FuncDerivPareto}
   \left\langle J^\prime(v,w), (\tilde{v}-v, \tilde{w} - w) \right\rangle = \jjnt_Q \Big[ \left[ \bm{z}\cdot \bm{u} +\kappa\lambda v\right](\tilde{v}-v) + \left[ \psi \theta +\mu(1-\lambda)w \right](\tilde{w} - w) \Big] \,dx\,dt,
   \end{equation}
where~$\left( \bm{u},p,\theta\right)$ is the state associated with~$(v,w)$ and~$\left(\bm{z},\Pi, \psi\right)$ solves~\eqref{eq:adjoint} with the final condition
   \[
(\bm{z},\psi)|_{t=T} = \left({P_H\!\left[\lambda \alpha \left( \bm{u}|_{t=T} - \bm{u}^T \right)\mathbf{1}_\omega\right]}, (1-\lambda)\beta\left( \theta|_{t=T} - \theta^T \right){\mathbf{1}_\omega} \right) .
   \]
   {In particular, $J$ is G\^ateaux-differentiable at every~$(v,w) \in \mathcal{U}$, with~$J^\prime(v,w) = ( \bm{z}\cdot\bm{u} + \kappa\lambda v, \psi\theta + \mu(1-\lambda)w ) \in L^2(Q)^2$.}
\end{lemma}

\begin{proof}
   {By Theorem~\ref{thm:IFT}, the control-to-state mapping~$G$ is of class~$C^\infty$ on~$\mathcal{U}$ and takes values in~$\mathcal{W}$.
   
   Since~$\mathcal{W} \hookrightarrow C^0([0,T];V) \times C^0([0,T];H^1(\Omega))$, the mapping
   $$
(\bm{u},\theta) \in \mathcal{W} \mapsto \frac{\lambda\alpha}{2}\int_\omega |\bm{u}(x,T) - \bm{u}^T(x)|^2 dx + \frac{(1-\lambda)\beta}{2}\int_\omega |\theta(x,T) - \theta^T(x)|^2 dx \in \mathbb{R}
   $$
   is quadratic and continuous, whence it is also of class~$C^\infty$.
   Therefore, the chain rule can be applied and for every direction~$(\tilde{v}-v,\tilde{w}-w)$ in~$L^\infty(Q)^2$ gives}
   \begin{align*}
   \begin{split}
      \left\langle J^\prime(v,w), (\tilde{v}-v, \tilde{w} - w) \right\rangle &= \int_\omega \left[ \lambda \alpha \left( \bm{u}(x,T) \!-\! \bm{u}^T(x) \right)\bm{y}(x,T) \!+\! (1 \!-\! \lambda)\beta\left( \theta(x,T) \!-\! \theta^T(x) \right)\varphi(x,T) \right] \,dx \\
      &+ \jjnt_Q \left[ \lambda\kappa v\,(\tilde{v}-v) + (1-\lambda)\mu w\,(\tilde{w} - w) \right] \,dx\,dt ,
   \end{split}
   \end{align*}
where~$(\bm{y},\pi,\varphi)$ solves~\eqref{eq:lin} with~$(v^1,w^1) = (v,w)$ and~$(v^2,w^2) = (\tilde{v}-v, \tilde{w}-w)$, that is, $(\bm{y},\varphi) = G^\prime(v,w)(\tilde{v}-v,\tilde{w}-w)$ {(due to~Theorem~\ref{thm:GateauxDerivative}, we know that this couple is also the limit of the quotients~$\epsilon^{-1}(\bm{u}_\epsilon - \bm{u},\theta_\epsilon - \theta)$ in the space~\eqref{eq:Space}).}

   {Multiplying~\eqref{eq:lin} by~$(\bm{z},\psi)$, \eqref{eq:adjoint} by~$(\bm{y},\varphi)$ and integrating by parts in~$Q$ (which is licit, in view of~\eqref{3.1p} and Lemma~\ref{lem:weakSolnAdj}), we find that
   $$
\int_\Omega [\bm{y}(\cdot\,,T)\cdot\bm{z}(\cdot\,,T) + \varphi(\cdot\,,T)\psi(\cdot\,,T)] \,dx = \jjnt_Q [ (\tilde{v}-v)\,\bm{u}\cdot\bm{z} + (\tilde{w}-w)\,\theta\psi ] \,dx\,dt .
   $$
   Since~$\bm{y}(\cdot\,,T) \in H$ and~$\bm{z}(\cdot\,,T) = P_H[\lambda\alpha(\bm{u}(\cdot\,,T) - \bm{u}^T)\mathbf{1}_\omega]$, this means that}
   \begin{align*}
   \begin{split}
      \int_\omega \big[ \lambda \alpha ( \bm{u}(x,T) &- \bm{u}^T(x) )\bm{y}(x,T) 
      + (1-\lambda)\beta\left( \theta(x,T) - \theta^T(x) \right)\varphi(x,T) \big] \,dx \\
      &=\jjnt_Q \left( {\bm{z}\cdot \bm{u}\,(\tilde{v}-v) + \psi \theta\,(\tilde{w} - w)} \right) \,dx\,dt,
   \end{split}
   \end{align*}
whence~\eqref{eq:FuncDerivPareto} holds.
\end{proof}

\begin{theorem} \label{thm:FixedPointParetoCharacterization}
   {Let~$\lambda \in \left]0,1\right[$ and~$(v^*,w^*) \in \mathcal{U}$ be given.
   Then~$(v^*,w^*)$ is a Pareto quasi-equilibrium for~$\{J_1,J_2\}$ with weights~$(\lambda,1-\lambda)$ if and only if}
   \begin{equation} \label{eq:FixedPointEqnPareto}
   (v^*,w^*) = \mathbb{P}{^\lambda}_\mathcal{U}\left( -\frac{1}{\kappa\lambda} \bm{z}\cdot \bm{u}, -\frac{1}{\mu(1-\lambda)}\psi\theta \right),
   \end{equation}
where~$(\bm{u},p,\theta)$ is the state associated with~$(v^*,w^*)$, $(\bm{z},\Pi,\psi)$ solves~\eqref{eq:adjoint} with control~$(v, w) = (v^*,w^*)$ and terminal condition~$(\bm{z},\psi)|_{t=T} = \left( {P_H\!\left[\lambda\alpha (\bm{u}|_{t=T} - \bm{u}^T)\mathbf{1}_\omega\right]}, (1-\lambda)\beta (\theta|_{t=T} - \theta^T){\mathbf{1}_\omega} \right)$ and~$\mathbb{P}{^\lambda}_\mathcal{U} : L^2(Q)^2 \rightarrow \mathcal{U}$ is the orthogonal projector {onto~$\mathcal{U}$ with respect to the scalar product
   \begin{equation} \label{eq:weightedScalarProduct}
\left( (v,w),(\tilde{v},\tilde{w}) \right)_\lambda := \kappa\lambda\,(v,\tilde{v})_{L^2(Q)} + \mu(1-\lambda)\,(w,\tilde{w})_{L^2(Q)} ,
   \end{equation}
which induces a norm equivalent to the usual one in~$L^2(Q)^2$.
   In particular, every minimizer of~$J := \lambda J_1 + (1-\lambda)J_2$ in~$\mathcal{U}$ satisfies~\eqref{eq:FixedPointEqnPareto}.}
\end{theorem}

   For the proof, it suffices to note that{, in view of~\eqref{eq:FuncDerivPareto}, the inequalities in Definition~\ref{def:quasiPareto} can be rewritten in the form
   $$
\left( (v^*,w^*) - \left( -\frac{1}{\kappa\lambda} \bm{z}\cdot \bm{u}, -\frac{1}{\mu(1-\lambda)}\psi\theta \right), (v-v^*,w-w^*) \right)_\lambda \geq 0 \quad \forall (v,w) \in \mathcal{U} ,
   $$
which is the classical characterization of~$\mathbb{P}^\lambda_\mathcal{U}$ (see, e.g., \cite{ekeland1999convex}); the last assertion follows from Lemma~\ref{lem:ParetoSufficient}~\textit{(b)}.

   When~$\mathcal{U}$ is a product of two convex closed subsets of~$L^2(Q)$ (as for the pointwise constraints of Section~\ref{sec:NE}), $\mathbb{P}^\lambda_\mathcal{U}$ acts componentwise and coincides with the usual orthogonal projector of~$L^2(Q)^2$ onto~$\mathcal{U}$.}

{
\begin{remark} \label{rem:fixedPoint}
   {\rm By Theorem~\ref{thm:FixedPointParetoCharacterization}, equation~\eqref{eq:FixedPointEqnPareto} characterizes the Pareto quasi-equilibria with weights~$(\lambda,1-\lambda)$; in the regime described by Corollary~\ref{CorPareto} below, it characterizes the unique minimizer of~$J$.
   The associated fixed-point mapping is a contraction when the Tikhonov parameters~$\kappa$ and~$\mu$ are large enough with respect to~$\alpha + \beta$;
   accordingly, the related iterates only can be ensured to converge in that case.
   Clearly, gradient-like, quasi-Newton or Newton-type algorithms must be preferred otherwise; see~\cite{CARVALHOCARA2020,CARVALHOCARALIMACO2025,CARAIRENE2020,CARA2021}.
   Let us also observe that~$\lambda$ is a potentially free parameter;
   according to Theorem~\ref{thm:existPareto}, each~$\lambda \in \left]0,1\right[$ furnishes a Pareto equilibrium and using various~$\lambda$ produces a family of equilibria that may enjoy different properties.
}\end{remark}
}

{
\begin{theorem} \label{thm:SecondOrderDerivPareto}
   Let~$\lambda \in \left[0,1\right]$ be given, let us endow~$\mathcal{A}$ with the norm in~$L^\infty(Q)^2$ and let us consider the trivial extension of~$J := \lambda J_1 + (1-\lambda)J_2$ to~$\mathcal{A}$.
   Then~$J$ is twice continuously differentiable in~$\mathcal{A}$ and for every~$(v,w) \in \mathcal{A}$ and every~$(\delta v,\delta w) \in L^\infty(Q)^2$, one has
   \begin{align} \label{eq:SecondDerivPareto}
   \begin{split}
   \left\langle J^{\prime\prime}(v,w)(\delta v,\delta w),(\delta v,\delta w) \right\rangle
   =&\ \lambda\alpha \int_\omega |\bm{y}(x,T)|^2 \,dx + (1-\lambda)\beta \int_\omega |\varphi(x,T)|^2 \,dx \\
   &+ \kappa\lambda \jjnt_Q |\delta v|^2 \,dx\,dt + \mu(1-\lambda) \jjnt_Q |\delta w|^2 \,dx\,dt \\
   &+ 2\jjnt_Q \left\{ \left[ \delta v\, \bm{y} - (\bm{y}\cdot\nabla)\bm{y} \right]\cdot \bm{z}
   + \left[ \delta w\, \varphi - \bm{y}\cdot\nabla\varphi \right] \psi \right\} dx\,dt ,
   \end{split}
   \end{align}
where~$(\bm{y},\pi,\varphi)$ solves~\eqref{eq:lin} with~$(v^1,w^1) = (v,w)$ and~$(v^2,w^2) = (\delta v,\delta w)$ and~$(\bm{z},\Pi,\psi)$ solves~\eqref{eq:adjoint} with control~$(v,w)$ and the terminal condition in~Lemma~\ref{lem:1stDerivOfFunctional}.
   Furthermore, if~$d = 2$, there exists~$C_0>0$ depending only on the data of the problem, $R$ and~$\|\bm{u}^T\| + \|\theta^T\|$ and independent of~$\alpha,\beta,\kappa,\mu$ and~$\lambda$, such that, for every~$(v,w) \in \mathcal{U}$ and every~$(\delta v,\delta w) \in L^\infty(Q)^2$, one has:
   \begin{equation} \label{eq:CoercivityPareto}
\left\langle J^{\prime\prime}(v,w)(\delta v,\delta w),(\delta v,\delta w) \right\rangle
\geq \left( \min\{\kappa\lambda,\,\mu(1-\lambda)\} - C_0(\alpha+\beta) \right) \|(\delta v,\delta w)\|_{L^2(Q)^2}^2 .
   \end{equation}
\end{theorem}

\begin{proof}
   The functional~$J$ is the sum of a quadratic continuous functional of~$(v,w)$ and the composition of~$G$ and the quadratic mapping
   $$
(\bm{u},\theta) \in \mathcal{W} \mapsto \frac{\lambda\alpha}{2}\int_\omega |\bm{u}(x,T) - \bm{u}^T(x)|^2 dx + \frac{(1-\lambda)\beta}{2}\int_\omega |\theta(x,T) - \theta^T(x)|^2 dx \in \mathbb{R} ,
   $$
which is well defined and smooth.
   Hence, from Theorem~\ref{thm:IFT} and the chain rule, $J$ is of class~$C^\infty$ in~$\mathcal{A}$ and in particular
   \begin{align*}
   \left\langle J^{\prime\prime}(v,w)(\delta v,\delta w),(\delta v,\delta w) \right\rangle
   =&\ \lambda\alpha \int_\omega \left[ |\bm{y}(\cdot\,,T)|^2 + \left( \bm{u}(\cdot\,,T) - \bm{u}^T \right)\cdot \bm{Y}(\cdot\,,T) \right] dx \\
   &+ (1-\lambda)\beta \int_\omega \left[ |\varphi(\cdot\,,T)|^2 + \left( \theta(\cdot\,,T) - \theta^T \right)\Theta(\cdot\,,T) \right] dx \\
   &+ \kappa\lambda \jjnt_Q |\delta v|^2 \,dx\,dt + \mu(1-\lambda) \jjnt_Q |\delta w|^2 \,dx\,dt ,
   \end{align*}
where~$(\bm{y},\varphi) = G^\prime(v,w)(\delta v,\delta w)$ and~$(\bm{Y},\Theta) = G^{\prime\prime}(v,w)\left[(\delta v,\delta w),(\delta v,\delta w)\right]$ solves~\eqref{eq:secondOrderState}.

   Multiplying~\eqref{eq:secondOrderState} by~$(\bm{z},\psi)$ and integrating by parts, as in the proof of Lemma~\ref{lem:1stDerivOfFunctional} and taking into account that~$\bm{Y}(\cdot\,,T) \in H$, we get
   $$
\begin{array}{l}\displaystyle
\lambda\alpha \int_\omega \left( \bm{u}(\cdot\,,T) - \bm{u}^T \right)\cdot \bm{Y}(\cdot\,,T) \,dx + (1-\lambda)\beta \int_\omega \left( \theta(\cdot\,,T) - \theta^T \right)\Theta(\cdot\,,T) \,dx
\\ \noalign{\smallskip} \displaystyle
\qquad\qquad
= 2\jjnt_Q \left\{ \left[ \delta v\, \bm{y} - (\bm{y}\cdot\nabla)\bm{y} \right]\cdot \bm{z} + \left[ \delta w\, \varphi - \bm{y}\cdot\nabla\varphi \right] \psi \right\} dx\,dt
\end{array}
   $$
and~\eqref{eq:SecondDerivPareto} follows.

   Let us now assume that~$d = 2$ and let us prove~\eqref{eq:CoercivityPareto}.
   
   From~\eqref{eq:aprioriStrong} and~(\textbf{A0}), we know that the states associated with controls in~$\mathcal{U}$ are bounded in~$\mathcal{W}$ by a constant depending only on the data and~$R$;
   hence, the terminal data of~$(\bm{z},\Pi,\psi)$ are bounded in~$L^2(\Omega)^d \times L^2(\Omega)$ by~$C(\alpha+\beta)$ and Lemma~\ref{lem:weakSolnAdj} gives
   $$
\|\bm{z}\|_{L^\infty(0,T;H)} + \|\bm{z}\|_{L^2(0,T;V)} + \|\psi\|_{L^\infty(0,T;L^2(\Omega))} + \|\psi\|_{L^2(0,T;H^1(\Omega))} \leq C(\alpha+\beta) ,
   $$
while Lemma~\ref{lem:ModelLinearizedSystem} gives the corresponding bound for~$(\bm{y},\varphi)$ by~$C\left( \|\delta v\| + \|\delta w\| \right)$.
   For~$d=2$, one has the Ladyzhenskaya inequality~$\|f\|_{L^4(Q)} \leq C\|f\|_{L^\infty(0,T;L^2(\Omega))}^{1/2}\|f\|_{L^2(0,T;H^1(\Omega))}^{1/2}$, whence
   $$
\left| \jjnt_Q \delta v\, (\bm{y}\cdot\bm{z}) \,dx\,dt \right| \leq \|\delta v\|\,\|\bm{y}\|_{L^4(Q)^d}\|\bm{z}\|_{L^4(Q)^d}
\leq C(\alpha+\beta) \|(\delta v,\delta w)\|_{L^2(Q)^2}^2
   $$
and
   $$
\left| \jjnt_Q \left[ (\bm{y}\cdot\nabla)\bm{y} \right]\cdot\bm{z} \,dx\,dt \right| \leq \|\bm{z}\|_{L^4(Q)^d}\|\bm{y}\|_{L^4(Q)^d}\|\bm{y}\|_{L^2(0,T;V)}
\leq C(\alpha+\beta) \|(\delta v,\delta w)\|_{L^2(Q)^2}^2 ;
   $$
the terms involving~$\varphi$ and~$\psi$ are estimated in the same way.
   Since the first two integrals in~\eqref{eq:SecondDerivPareto} are nonnegative, this gives~\eqref{eq:CoercivityPareto}.
\end{proof}

\begin{remark} \label{rem:3D}
   {\rm The identity~\eqref{eq:SecondDerivPareto} holds for~$d = 2$ and~$d=3$;
   in particular, all the integrals therein are finite, since~$(\bm{y},\varphi) \in \mathcal{W}$ by Theorem~\ref{thm:IFT}, so that~$(\bm{y}\cdot\nabla)\bm{y} \in L^2(Q)^d$.
   For~$d=3$, however, these terms are controlled only through the~$L^\infty(Q)^2$-norm of the direction: for instance,
   $$
\left| \jjnt_Q \left[ (\bm{y}\cdot\nabla)\bm{y} \right]\cdot\bm{z} \,dx\,dt \right| \leq \|\bm{z}\|_{L^2(Q)^d}\|(\bm{y}\cdot\nabla)\bm{y}\|_{L^2(Q)^d} \leq C(\alpha+\beta)\|(\bm{y},\varphi)\|_{\mathcal{W}}^2 ,
   $$
   and the~$\mathcal{W}$-norm of~$(\bm{y},\varphi)$ is estimated by the~$L^\infty(Q)^2$-norm of~$(\delta v,\delta w)$, in accordance with Remark~\ref{rem:twoNorms}.
   Accordingly, \eqref{eq:CoercivityPareto} is not available when~$d=3$ and a second order analysis in three dimensions should rather be carried out in the framework of~\cite{casas2012second}, where the coercivity of~$J^{\prime\prime}$ in the~$L^2$-norm is replaced by the following property:
   if~$\{(v^k,w^k)\} \subset \mathcal{U}$, $(\delta v^k,\delta w^k) \to (0,0)$ weakly in~$L^2(Q)^2$ and~$\|(\delta v^k,\delta w^k)\|_{L^\infty(Q)^2} \leq M$, then
   $$
\liminf_k \left\langle J^{\prime\prime}(v^k,w^k)(\delta v^k,\delta w^k),(\delta v^k,\delta w^k) \right\rangle
\geq \min\{\kappa\lambda,\,\mu(1-\lambda)\} \liminf_k \|(\delta v^k,\delta w^k)\|_{L^2(Q)^2}^2 .
   $$
   This property does hold for~$d=3$:
   the corresponding~$(\bm{y}^k,\varphi^k)$ are bounded in~$\mathcal{W}$ and converge to zero in~$L^\infty(0,T;H) \cap L^2(0,T;V)$ and~$L^\infty(0,T;L^2(\Omega)) \cap L^2(0,T;H^1(\Omega))$, hence, by interpolation, in~$L^2(0,T;H^s(\Omega)^d)$ for every~$s<2$;
   since~$H^s(\Omega) \hookrightarrow L^\infty(\Omega)$ for~$s>3/2$, all the terms in the last integral of~\eqref{eq:SecondDerivPareto} tend to zero.
   The complete second order analysis along these lines, including the associated cone of critical directions, is left for future work;
   see~\cite{casas2012second} and for bilinear controls, \cite{casas2026boundary}.
}\end{remark}
}

   Combining Lemma~\ref{lem:ParetoSufficient} and Theorems~\ref{thm:existPareto}, \ref{thm:FixedPointParetoCharacterization} and~\ref{thm:SecondOrderDerivPareto}, we get the following:

\begin{corollary}\label{CorPareto}
   { Assume that~$d=2$ (see Remark~\ref{rem:3D}) and let~$\lambda \in \left]0,1\right[$ be such that}
   \begin{equation} \label{eq:CondnParametersPareto}
   { \min\{\kappa\lambda,\,\mu(1-\lambda)\} - C_0(\alpha + \beta) > 0 ,}
   \end{equation}
   {where the constant~$C_0$ is furnished by~Theorem~\ref{thm:SecondOrderDerivPareto}.
   Then~$J := \lambda J_1 + (1-\lambda)J_2$ is strictly convex on~$\mathcal{U}$ and possesses exactly one minimizer~$(v^*,w^*)$, which is a Pareto equilibrium for~$\{J_1,J_2\}$.
   Moreover, for~$(\tilde{v},\tilde{w}) \in \mathcal{U}$, the following assertions are equivalent: (i)~$(\tilde{v},\tilde{w}) = (v^*,w^*)$; (ii)~$(\tilde{v},\tilde{w})$ is a Pareto quasi-equilibrium for~$\{J_1,J_2\}$ with weights~$(\lambda,1-\lambda)$; (iii)~$(\tilde{v},\tilde{w})$ solves the fixed-point equation~\eqref{eq:FixedPointEqnPareto}.
   In particular, $(v^*,w^*)$ is the unique Pareto quasi-equilibrium associated with this~$\lambda$.}
\end{corollary}
{
\begin{proof}
   For~$(v,w) \neq (\tilde{v},\tilde{w})$ in~$\mathcal{U}$, the segment joining them lies in~$\mathcal{U} \subset \mathcal{A}$, so that~$g(t) := J\left( (v,w) + t(\tilde{v}-v,\tilde{w}-w) \right)$ is of class~$C^2$ on~$[0,1]$ by Theorem~\ref{thm:SecondOrderDerivPareto}, with~$g^{\prime\prime}(t) \geq ( \min\{\kappa\lambda,\,\mu(1-\lambda)\} - C_0(\alpha+\beta) ) \|(\tilde{v}-v,\tilde{w}-w)\|_{L^2(Q)^2}^2 > 0$, by~\eqref{eq:CoercivityPareto} and~\eqref{eq:CondnParametersPareto}.
   Hence, $J$ is strictly convex on~$\mathcal{U}$ and by Theorem~\ref{thm:existPareto}, it has exactly one minimizer, which is a Pareto equilibrium.
   The equivalence of~(i) and~(ii) follows from Lemma~\ref{lem:ParetoSufficient}~\textit{(b)}, $J$ being convex with a unique minimizer, and that of~(ii) and~(iii) is Theorem~\ref{thm:FixedPointParetoCharacterization}.
\end{proof}
}

{
\begin{remark} \label{rem:checkC0}
   {\rm The constant~$C_0$ in Theorem~\ref{thm:SecondOrderDerivPareto} depends only on~$\nu$, $\sigma$, $\Omega$, $T$, $\|\bm{g}\|_{L^\infty(Q)^d}$, $\|(\bm{u}_0,\theta_0)\|_{V\times H^1(\Omega)}$, $\|\bm{u}^T\| + \|\theta^T\|$ and the constant~$R$ in~(\textbf{A0}), and not on~$\alpha$, $\beta$, $\kappa$, $\mu$ and~$\lambda$.
   Consequently, \eqref{eq:CondnParametersPareto} holds in either of the following situations:
\begin{itemize}
   \item[(i)] $\alpha$ and~$\beta$ are given and the Tikhonov parameters are large enough; taking for instance~$\lambda = 1/2$, it suffices that~$\min\{\kappa,\mu\} > 2C_0(\alpha+\beta)$;
   \item[(ii)] $\kappa$, $\mu$ and~$\lambda$ are given and~$\alpha + \beta < \min\{\kappa\lambda,\mu(1-\lambda)\}/C_0$.
\end{itemize}
   Thus, Corollary~\ref{CorPareto} describes a strongly regularized regime, in which the cost of the controls dominates the terminal observation.
   Let us also note that the functionals~\eqref{eq:PerfCrit1}--\eqref{eq:PerfCrit2} are not convex in general, so that Lemma~\ref{lem:ParetoNecessary}~\textit{(a)} does not apply and Corollary~\ref{CorPareto} does not assert that every Pareto equilibrium is obtained by scalarization.
   Nevertheless, by Lemmas~\ref{lem:1stDerivOfFunctional} (with~$\lambda \in \{0,1\}$) and~\ref{lem:ParetoNecessary}~\textit{(b)}, every Pareto equilibrium for~$\{J_1,J_2\}$ is a Pareto quasi-equilibrium with weights~$(\lambda,1-\lambda)$ for some~$\lambda \in [0,1]$ and if~$d=2$ and this~$\lambda$ satisfies~\eqref{eq:CondnParametersPareto}, it is the unique minimizer of~$\lambda J_1 + (1-\lambda)J_2$.
}\end{remark}
}

\section{The multi-objective multiplayer model} \label{sec:NE}

   In this section, we study a system with multiple competing agents, focusing on how each player selects his/her controls to minimize individual costs.
   
   We introduce the concept of {\it Nash equilibrium} and provide a characterization via G\^ateaux derivatives as a coupled system of state and adjoint equations.
   Under suitable assumptions on the control sets, we prove an existence result.

   Thus, let us consider that~$N$ agents are allowed to act on the system;
   recall that~$\mathcal{N}$ stands for~$\{1, \dots, N\}$.
   For every~$i \in \mathcal{N}$, let us introduce a set~$\mathcal{U}_i \subset L^\infty(Q)^2$, closed in~$L^2(Q)^2$ and convex, comprising the controls that are admissible for the $i$-th player.
   For a strategy profile
   \[
\left\{ (v^i,w^i) \right\}_{i=1}^N \in \mathcal{U} := \Pi_{i=1}^N \mathcal{U}_i,
   \]
the state system~\eqref{eq:mainModel} reads as follows:
   \begin{equation} \label{eq:NashModel}
   \begin{cases}
      \bm{u}_t - \nu \Delta \bm{u} + \left( \bm{u} \cdot \nabla \right) \bm{u} + \nabla p = \theta\bm{g} + \left(\sum_{i=1}^N v^i \right)\bm{u} &\text{ in } Q,\\
      \theta_t - \sigma \Delta \theta + \left( \bm{u}\cdot \nabla\right)\theta = \left(\sum_{i=1}^N w^i\right) \theta &\text{ in } Q, \\
      \nabla \cdot \bm{u} = 0 &\text{ in } Q,\\
      \dis \bm{u} = 0 \text{ and } \frac{\partial\theta}{\partial{\bm{\nu}}} = 0 &\text{ on } \Sigma, \\
      \bm{u}|_{t=0} = \bm{u}_0 , \ \  \theta|_{t=0} = \theta_0. & 
   \end{cases}
   \end{equation}
   
   We now fix some notations:
   first, $\mathcal{U} := \Pi_{j=1}^N \mathcal{U}_j$;
   secondly, for each~$i \in \mathcal{N}$ we set~$\mathcal{U}_{-i} := \Pi_{j\neq i} \mathcal{U}_j$ and finally, for any~$\bm{a} \in \mathcal{U}$, we set
   $$
\bm{a}^{-i} := \left(\bm{a}^1,...,\bm{a}^{i-1},\bm{a}^{i+1},...,\bm{a}^N\right) \in \mathcal{U}_{-i}
   $$ 
and we identify~$\bm{a}$ and~$(\bm{a}^i;\bm{a}^{-i})$.

   { The set~$\mathcal{U}$ is convex, contained in~$L^\infty(Q)^{2N}$ and closed in~$L^2(Q)^{2N}$.
   Throughout this section, it will be assumed that

\begin{itemize}

   \item[(\textbf{A1})] There exists~$R>0$ such that
   \[
|v| \leq R \ \text{ and } \ |w| \leq R \quad \forall (v,w) \in \mathcal{U}_i, \ \ \forall i \in \mathcal{N} ;
   \]

   \item[(\textbf{A1}$^\prime$)] For every~$\bm{a} \in \mathcal{U}$, the sum of control belongs to~$\mathcal{A}$, that is,
   \[
\Big( \sum_{j=1}^N v^j , \sum_{j=1}^N w^j \Big) \in \mathcal{A} ,
   \]
so that the state~$(\bm{u},p,\theta)$ associated with~$\bm{a}$ through~\eqref{eq:NashModel} is the unique strong solution furnished by Theorem~\ref{eq:MainExistence} and the results of Section~\ref{sec:ControlToState} are available for it.

\end{itemize}

   Assumption~(\textbf{A1}) is satisfied, for instance, by the sets defined by pointwise constraints,
   \[
\mathcal{U}_i = \left\{ (v,w) \in L^\infty(Q)^2 : a_i \leq v \leq b_i \ \text{ and } \ c_i \leq w \leq d_i \ \text{ a.e.\ in } Q \right\},
   \]
with~$a_i \leq b_i$ and~$c_i \leq d_i$ in~$L^\infty(Q)$.
   In this case, $\mathbb{P}_{\mathcal{U}_i}$ is the pointwise truncation
   $$
(v,w) \mapsto \left( \max\{a_i,\min\{v,b_i\}\}, \max\{c_i,\min\{w,d_i\}\} \right).
   $$
   
   Note that, thanks to~(\textbf{A1}), the sums of controls are bounded in~$L^\infty(Q)^2$ by~$NR$.
   Hence, (\textbf{A1}$^\prime$) holds automatically if~$d=2$ and it also holds if~$d=3$ and~$\|(\bm{u}_0,\theta_0)\|_{V \times H^1(\Omega)} \leq \delta$, where~$\delta = \delta(NR) > 0$ is as in Theorem~\ref{eq:MainExistence}.
   
   Moreover, by~\eqref{eq:aprioriStrong}, the corresponding states are bounded in~$\mathcal{W}$ by a constant depending only on the data and~$NR$.}

   Let us introduce the equilibrium concepts used in this section.
   We start from a general family of performance criteria and then specialize to a quadratic setting tailored for the Boussinesq system.

\begin{definition} \label{def:NashNE}
   Let the criteria~$J_i : \mathcal{U} \to \mathbb{R}$ be given for~$i = 1, \dots, N$.
\begin{itemize}
   \item[(a)] We say that~$\bm{a}^* \in \mathcal{U}$ is a Nash equilibrium under these criteria if, for each~$i \in \mathcal{N}$,
      $$
   \bm{a}^{*,i} \in \argmin_{\bm{a}^i \in \mathcal{U}_i} J_i(\bm{a}^i,\bm{a}^{*,-i}).
      $$
   \item[(b)] Assume that, for each~$\bm{a}^{-i} \in \mathcal{U}_{-i}$, the functional~$\bm{a}^i \mapsto J_i(\bm{a}^i,\bm{a}^{-i})$ is G\^ateaux-differentiable (at each point~$\bm{a}^i \in \mathcal{U}_i$, in every admissible direction). We say~$\bm{a}^* \in \mathcal{U}$ is a Nash quasi-equilibrium for the criteria~$J_i$ if, for each~$i \in \mathcal{N}$,
      $$
   \left\langle D_iJ_i(\bm{a}^{*,i};\bm{a}^{*,-i}),\bm{a}^i - \bm{a}^{*,i}\right\rangle := \lim_{\epsilon \rightarrow {0^+}} \left[ \frac{{ J_i(\bm{a}^{*,i} + \epsilon(\bm{a}^i - \bm{a}^{*,i}); \bm{a}^{*,-i}) - J_i(\bm{a}^{*,i}; \bm{a}^{*,-i})} }{\epsilon} \right] \geq 0,
      $$
   for every~$\bm{a}^i \in \mathcal{U}_i$ {(as in~\eqref{eq:GateauxDerivative}, the limit is one-sided, since~$\mathcal{U}_i$ is convex)}.
\end{itemize}
\end{definition}

   A Nash quasi-equilibrium satisfies a first-order optimality condition for each player, but not necessarily a global minimality condition.
   On the other hand, if for every~$i$ and every fixed~$\bm a^{-i}$ the functional~$\bm a^i\mapsto J_i(\bm a^i;\bm a^{-i})$ is strictly convex, then any Nash quasi-equilibrium is in fact a Nash equilibrium, since the first-order conditions are sufficient for optimality.

   Let us now specify the class of cost functionals considered in this section.

\begin{definition}
   For each~$i$, let the targets~$\bm{u}^T_i \in L^2(\Omega)^d$ and~$\theta^T_i \in L^2(\Omega)$ and the constants~$\alpha^i,\beta^i,\kappa^i,\mu^i > 0$ be given.
   For any~$\bm{a} \in \mathcal{U}$, with~$\bm{a} = ((v^1,w^1),\dots,(v^N,w^N))$, player~$i$ has the following performance criterion for strategy~$(v^i,w^i)$, assuming the others choose~$(v^j,w^j)$, with~$j\neq i$:
\begin{align} \label{eq:PerfCritNash}
   \begin{split}
         J_i(\bm{a}^i;\bm{a}^{-i}) :=& \frac{1}{2}\int_{\omega_i}\left\{\alpha^i|\bm{u}(x,T) - \bm{u}^T_i(x)|^2 + \beta^i|\theta(x,T) - \theta^T_i(x)|^2 \right\} dx \\
         +& \frac{1}{2}\jjnt_Q \left\{ \kappa^i|v^i(x,t)|^2 + \mu^i|w^i(x,t)|^2 \right\} \,dx\,dt .
   \end{split}
\end{align}
\end{definition}

   In particular, $J_i$ penalizes deviations from the desired targets~$(\bm{u}^T_i,\theta^T_i)$ on~$\omega_i$, as well as the~$L^2$ norms of the controls~$(v^i,w^i)$.

   We now derive the G\^ateaux derivative of~$J_i$ and establish the strict convexity under suitable conditions on the parameters.

\begin{lemma}\label{lem:NashLemma} For every~$i \in \mathcal{N}$ and every~$\bm{a}^{-i}  \in \mathcal{U}_{-i}$, the functional~$J_i~$ is G\^ateaux-differentiable at any~$\bm{a}^{i}  \in \mathcal{U}_{i}$ in any direction~$\tilde{\bm{a}}^i \in \mathcal{U}_{i}$.
   Moreover,
   \begin{align} \label{eq:1stDerivFuncNash}
      \begin{split}
               \left\langle D_iJ_i(\bm{a}^i;\bm{a}^{-i}), \tilde{\bm{a}}^i \right\rangle = \jjnt_Q \left\{ ( \bm{z}^i\cdot \bm{u} + \kappa^iv^i )(\tilde{v}^i - v^i) + ( \psi^i\theta + \mu^i w^i )(\tilde{w}^i - w^i) \right\}\,dx\,dt,
      \end{split}
   \end{align}
where~$(\bm{u},p,\theta)$ is the state associated with~$\sum_{j=1}^N \bm{a}^j$ and~$\left( \bm{z}^i,\Pi^i,\psi^i \right)$ is the solution to~\eqref{eq:adjoint} corresponding to the control~$(v,w) = \sum_{j=1}^N \bm{a}^j~$ and the terminal condition
   \[
(\bm{z}^i,\psi^i)|_{t=T} = \left({ P_H\!\left[\alpha^i(\bm{u}|_{t=T} - \bm{u}^T_i)\mathbf{1}_{\omega_i}\right]},\beta^i(\theta|_{t=T} - \theta^T_i)\mathbf{1}_{\omega_i} \right).
   \]
   
   {Furthermore, if~$d=2$,} for each~$i \in \mathcal{N}$ there exists a constant~$C > 0$ independent of~$\kappa^i,\mu^i,\alpha^i$ and~$\beta^i$, such that, for every~$\bm{a}^{-i} \in \mathcal{U}_{-i}$, if 
      \begin{equation} \label{eq:CondnParametersNash}
{ \min\{\kappa^i,\mu^i\} - C \left( \alpha^i + \beta^i \right) > 0,}
      \end{equation}
then the functional~$\bm{a}^i \in \mathcal{U}_i \mapsto J_i\left( \bm{a}^i; \bm{a}^{-i} \right) \in \mathbb{R}$ is strictly convex.

   Finally, let~$i \in \mathcal{N}$ be given and let us assume that the conditions~\eqref{eq:CondnParametersNash} hold and~$\bm{a}^{-i} \in \mathcal{U}_{-i}$.
   Then, the functional~$\bm{a}^i \in \mathcal{U}_i \mapsto J_i(\bm{a}^i;\bm{a}^{-i}) \in \mathbb{R}$ admits a unique minimizer~$\bm{a}^{*,i}$, which must solve the fixed-point equation
      \begin{equation} \label{eq:DirectionalFixedPointEqnNash}
      \bm{a}^{*,i} = \mathbb{P}_{\mathcal{U}_i}\left( -\frac{1}{\kappa^i} \bm{z}^{*,i} \cdot \bm{u}^{*}, -\frac{1}{\mu^i} \psi^{*,i} \theta^* \right),
      \end{equation}
   where~$(\bm{u}^*,p^*,\theta^*)$ is the state associated with~$\bm{a}^{*,i} + \sum_{j\neq i} \bm{a}^j$ and~$\left( \bm{z}^{*,i},\Pi^{*,i},\psi^{*,i} \right)$ is the solution to~\eqref{eq:adjoint} corresponding to the control~$(v,w) = \bm{a}^{*,i} + \sum_{j\neq i} \bm{a}^j~$ together with the final condition~$(\bm{z}^{*,i},\psi^{*,i})|_{t=T} = \left({ P_H\!\left[\alpha^i(\bm{u}^*|_{t=T} - \bm{u}^T_i)\mathbf{1}_{\omega_i}\right]},\beta^i(\theta^*|_{t=T} - \theta^T_i)\mathbf{1}_{\omega_i} \right)$.
\end{lemma}

\begin{proof}
   Let us note that
   $$
(v^\epsilon,w^\epsilon) := \left( 1 -\epsilon\right) \bm{a}^i + \epsilon \tilde{\bm{a}}^i + \sum_{j\neq i} \bm{a}^j = \left( 1 -\epsilon\right) \sum_{j=1}^N \bm{a}^j + \epsilon \left( \tilde{\bm{a}}^i + \sum_{j \neq i} \bm{a}^j \right) .
   $$
   
   Then Theorem~\ref{thm:GateauxDerivative} implies
   \begin{equation} \label{eq:DerivStateNash}
   \frac{1}{\epsilon} \left( { (\bm{u}^\epsilon, \theta^\epsilon) - (\bm{u}, \theta)} \right) \to { \left( \bm{y}^i,\varphi^i \right)} \ { \text{ in the space~\eqref{eq:Space}}} \ \text{ as } \ \epsilon \to 0 ,
   \end{equation}
where~$(\bm{y}^i,\pi^i,\varphi^i)$ solves~\eqref{eq:lin} with~$(v^1,w^1) = \sum_{j=1}^N \bm{a}^j$ and~$(v^2,w^2) = \tilde{\bm{a}}^i - \bm{a}^i$.

   Let us introduce the adjoint state~$(\bm{z}^i,\Pi^i,\psi^i)$.
   By differentiating the functional~$J_i, $ using relation~\eqref{eq:DerivStateNash} above, and integrating by parts, as in Lemma \ref{lem:1stDerivOfFunctional}, we derive the identity~\eqref{eq:1stDerivFuncNash}.
   
   For the other assertions, it suffices to argue as in the proof of~Theorem~\ref{thm:SecondOrderDerivPareto}, {using Theorem~\ref{thm:IFT} and the chain rule}.
\end{proof}

   The final part of Lemma~\ref{lem:NashLemma} shows that the optimal response of player~$i$, given the strategies~$\bm a^{-i}$ of the remaining players, can be computed as the projection on~$\mathcal U_i$ of a state-dependent feedback law involving the adjoint variables.
   This motivates the introduction of the {\it best-response operator} defined below.

   {Let us recall that~$\mathcal{U}$ is convex, bounded in~$L^\infty(Q)^{2N}$ by~(\textbf{A1}) and closed in~$L^2(Q)^{2N}$ and that the state is well defined for every profile, by~(\textbf{A1}$^\prime$).}

   For each~$\bm a\in\mathcal U$, let~$(\bm{u},p,\theta)$ and~$(\bm z^i,\Pi^i,\psi^i)$ respectively be the state associated with~$\sum_{j=1}^N \bm{a}^j$ and the adjoint state corresponding to this control and the terminal condition
   \[
(\bm z^i,\psi^i)|_{t=T}
= \Bigl({P_H\bigl[}\alpha^i\bigl(\bm u|_{t=T}-\bm{u}^T_i\bigr)\mathbb I_{\omega_i}{ \bigr]},\;
     \beta^i\bigl(\theta|_{t=T}-\theta^T_i\bigr)\mathbb I_{\omega_i}\Bigr).
   \]
   We define the best-response operator~$\Lambda:\mathcal U\to\mathcal U$ by setting
   \[
\Lambda(\bm a)
:=\Big(
\mathbb{P}_{\mathcal U_i}\Big(-\frac{1}{\kappa^i}\bm z^i\cdot\bm u,
               -\frac{1}{\mu^i}\psi^i\theta\Big)
\Big)_{i=1}^N.
   \]

   {If, in addition, the conditions~\eqref{eq:CondnParametersNash} hold, Lemma~\ref{lem:NashLemma}~{\it(c)} shows that, for each fixed~$\bm a^{-i}$, the component~$\Lambda_i(\bm a)$ is the unique minimizer of~$J_i(\cdot\,;\bm a^{-i})$ in~$\mathcal U_i$, so that~$\Lambda(\bm a)$ collects the optimal responses of all players for the profile~$\bm a$.}

\begin{lemma}\label{lemma:5.4}
   {Under the assumptions~\textnormal{(\textbf{A1})} and~\textnormal{(\textbf{A1}$^\prime$),} for arbitrary positive parameters~$\alpha^i,\beta^i,\kappa^i,\mu^i$,} the best-response operator~$\Lambda:\mathcal U\to\mathcal U$ admits at least one fixed-point~$\bm a^*=\big((v^{*,i},w^{*,i})\big)_{i=1}^N$ in~$\mathcal U$.
\end{lemma}

\begin{proof}
   We start by proving the compactness of the mapping~$\Lambda$.
   
   Thus, let the sequence~$\left\{ \bm{a}^n \right\}$ be given in~$\mathcal{U}$.
   {Thanks to~(\textbf{A1}), the controls~$\sum_{j=1}^N \bm{a}^{j,n}$ are bounded in~$L^\infty(Q)^2$ and by~(\textbf{A1}$^\prime$), the corresponding states are strong solutions.
   Hence, the a priori estimate~\eqref{eq:aprioriStrong} gives
   $$
\begin{aligned}
&\bm{u}^n \ \text{is bounded in} \ L^\infty(0,T;V) \cap L^2(0,T;D(A)) \cap H^1(0,T;H), \\
&\theta^n \ \text{is bounded in} \ L^\infty(0,T;H^1(\Omega)) \cap L^2(0,T;D(A_N)) \cap H^1(0,T;L^2(\Omega)).
\end{aligned}
   $$
   Since the embeddings~$D(A) \hookrightarrow V$ and~$H^2(\Omega) \hookrightarrow H^1(\Omega)$ are compact, Aubin--Lions' Lemma{~\cite{aubin1963analyse,lions1969quelques}}, in the form of~\cite[Cor.~4]{simon1987compact}, applied to the triplets~$D(A) \subset V \subset H$ and~$H^2(\Omega) \subset H^1(\Omega) \subset L^2(\Omega)$, yields the strong convergence in~$L^2(0,T;V)$ and~$L^2(0,T;H^1(\Omega))$:
   since~$V \hookrightarrow H$ and~$H^1(\Omega) \hookrightarrow L^2(\Omega)$ are compact and the time derivatives are bounded in~$L^2(0,T;H)$ and~$L^2(0,T;L^2(\Omega))$, \cite[Cor.~8]{simon1987compact}, applied to the triplets~$V \subset H \subset H$ and~$H^1(\Omega) \subset L^2(\Omega) \subset L^2(\Omega)$, yields strong convergence in~$C^0([0,T];H)$ and~$C^0([0,T];L^2(\Omega))$.
   In particular, $\bm{u}^n(\cdot\,,T) \to \bm{u}(\cdot\,,T)$ in~$H$ and~$\theta^n(\cdot\,,T) \to \theta(\cdot\,,T)$ in~$L^2(\Omega)$, so that the terminal data~$\alpha^i(\bm{u}^n(\cdot\,,T)-\bm{u}^T_i)\mathbf{1}_{\omega_i}$ and~$\beta^i(\theta^n(\cdot\,,T)-\theta^T_i)\mathbf{1}_{\omega_i}$ converge in~$L^2$.
   
   By Lemma~\ref{lem:weakSolnAdj}, the adjoint states~$(\bm{z}^{i,n},\psi^{i,n})$ are bounded in~$[L^\infty(0,T;H) \cap L^2(0,T;V)] \times [L^\infty(0,T;L^2(\Omega)) \cap L^2(0,T;H^1(\Omega))]$, with~$(\bm{z}^{i,n}_t,\psi^{i,n}_t)$ bounded in~$L^2(0,T;V') \times L^2(0,T;H^1(\Omega)')$; the Aubin--Lions Lemma (triplets~$V \subset H \subset V'$ and~$H^1(\Omega) \subset L^2(\Omega) \subset H^1(\Omega)'$) then gives strong convergence in~$L^2(Q)^d$ and in~$L^2(Q)$.
   For the adjoint states, no convergence in~$C^0([0,T];H)$ is available, since the embedding of~$\{\bm{z} \in L^2(0,T;V) : \bm{z}_t \in L^2(0,T;V')\}$ into~$C^0([0,T];H)$ is continuous but not compact, see~\cite{migorski1995counterexample}.
   
   Summarizing, at least for a subsequence, one has:}
   \begin{equation} \label{eq:ConvergencesNash0}
   \begin{cases}
      \bm{u}^n \rightarrow \bm{u} \text{ strongly in } C^0\left( \left[0,T\right]; H \right) \cap L^2(0,T;V), \\
      \theta^n \rightarrow \theta \text{ strongly in } C^0\left( \left[0,T\right]; L^2(\Omega) \right) \cap L^2(0,T;H^1(\Omega)), \\
      {\bm{z}^{i,n} \rightarrow \bm{z}^i \text{ strongly in } L^2(Q)^d \ \text{ for all } i \in \mathcal{N}}, \\
      {\psi^{i,n} \rightarrow \psi^i \text{ strongly in } L^2(Q) \ \text{ for all } i \in \mathcal{N}}.
   \end{cases}
   \end{equation}
   
   {Let us now estimate the products~$\bm{u}^n\cdot\bm{z}^{i,n}$ and~$\theta^n\psi^{i,n}$.
   We write
   $$
\bm{u}^n\cdot\bm{z}^{i,n} - \bm{u}\cdot\bm{z}^i = (\bm{u}^n - \bm{u})\cdot\bm{z}^{i,n} + \bm{u}\cdot(\bm{z}^{i,n} - \bm{z}^i)
   $$
   and we use H\"older's inequality with exponents~$(2,3,6)$, the embedding~$H^1(\Omega) \hookrightarrow L^6(\Omega)$ and the interpolation inequality~$\|f\|_{L^3(\Omega)} \leq C\|f\|^{1/2}\|f\|^{1/2}_{H^1(\Omega)}$, valid for~$d \leq 3$.
   This gives for a.e.~$t \in \left]0,T\right[$ the following:
   $$
\left\|(\bm{u}^n - \bm{u})\cdot\bm{z}^{i,n}\right\| \leq \|\bm{u}^n - \bm{u}\|_{L^3(\Omega)^d}\|\bm{z}^{i,n}\|_{L^6(\Omega)^d}
\leq C\|\bm{u}^n - \bm{u}\|^{1/2}\|\bm{u}^n - \bm{u}\|_V^{1/2}\|\bm{z}^{i,n}\|_V
   $$
and
   $$
\left\|\bm{u}\cdot(\bm{z}^{i,n} - \bm{z}^i)\right\| \leq \|\bm{u}\|_{L^6(\Omega)^d}\|\bm{z}^{i,n} - \bm{z}^i\|_{L^3(\Omega)^d}
\leq C\|\bm{u}\|_V\|\bm{z}^{i,n} - \bm{z}^i\|^{1/2}\|\bm{z}^{i,n} - \bm{z}^i\|_V^{1/2} .
   $$
   Squaring, integrating in~$\left]0,T\right[$ and using the Cauchy--Schwarz inequality, we obtain
   $$
\left\|\bm{u}^n\cdot\bm{z}^{i,n} - \bm{u}\cdot\bm{z}^i\right\|^2_{L^2(Q)}
\leq C\left( \sup_{\left[0,T\right]}\|(\bm{u}^n-\bm{u})(t)\| + \|\bm{z}^{i,n} - \bm{z}^i\|_{L^2(Q)^d} \right),
   $$
where~$C$ depends only on the uniform bounds of the~$\bm{u}^n$ in~$L^\infty(0,T;V)$ and the~$\bm{z}^{i,n}$ in~$L^2(0,T;V)$.
   Arguing in the same way for the second product with~$H^1(\Omega)$ instead of~$V$ we also find that
   $$
\left\|\theta^n\psi^{i,n} - \theta\psi^i\right\|^2_{L^2(Q)}
\leq C\left( \sup_{\left[0,T\right]}\|(\theta^n-\theta)(t)\| + \|\psi^{i,n} - \psi^i\|_{L^2(Q)} \right).
   $$
   Hence, in view of~\eqref{eq:ConvergencesNash0},}
   \begin{equation} \label{eq:ConvergencesNash1}
   {\bm{u}^n\cdot \bm{z}^{i,n} \rightarrow \bm{u}\cdot \bm{z}^{i}
   \ \text{ and } \
   \theta^n\psi^{i,n} \rightarrow \theta\psi^{i}
   \ \text{ strongly in } L^2(Q), \ \text{ for all } i \in \mathcal{N}.}
   \end{equation}

   {Let us identify the limits in~\eqref{eq:ConvergencesNash0}.
   Since~$\mathcal{U}$ is bounded in~$L^\infty(Q)^{2N}$ by~(\textbf{A1}), convex and closed in~$L^2(Q)^{2N}$, we may also assume that~$\bm{a}^n \to \bm{a}$ weakly in~$L^2(Q)^{2N}$, with~$\bm{a} \in \mathcal{U}$.
   The controls~$\sum_{j=1}^N \bm{a}^{j,n}$ are bounded by~$NR$ and converge weakly to~$\sum_{j=1}^N \bm{a}^{j}$ in~$L^2(Q)^2$, and the terminal data of the adjoint states converge in~$L^2$; hence, by Lemma~\ref{lem:weakStrongCont} applied with~$R^\prime = NR$, $(\bm{u},\theta)$ is the state associated with~$\sum_{j=1}^N \bm{a}^{j}$ and~$(\bm{z}^i,\psi^i)$ are the corresponding adjoint states, for every~$i \in \mathcal{N}$.
   Let us then set
   $$
b_i := \mathbb{P}_{\mathcal{U}_i}\left(-\frac{1}{\kappa^i}\bm{u}\cdot\bm{z}^{i} , -\frac{1}{\mu^i} \theta \psi^{i} \right)
\ \ (i \in \mathcal{N})
\ \ \text{ and } \ \ \bm{b} := (b_1, \dots, b_N) ,
\ \ \text{ so that } \ \ \bm{b} = \Lambda(\bm{a}) .
   $$
   Since the orthogonal projector onto a closed convex subset of a Hilbert space is nonexpansive (see, e.g., \cite{ekeland1999convex}), one has
   $$
\left\|\Lambda\left(\bm{a}^n \right)_i - b_i \right\|_{L^2(Q)^2}
\leq \frac{1}{\kappa^i}\left\|\bm{u}^n\cdot\bm{z}^{i,n} - \bm{u}\cdot\bm{z}^i\right\|_{L^2(Q)}
+ \frac{1}{\mu^i}\left\|\theta^n\psi^{i,n} - \theta\psi^i\right\|_{L^2(Q)}
   $$
for every~$i \in \mathcal{N}$ and consequently,}
   $$
\Lambda(\bm{a}^n) \rightarrow \bm{b} { = \Lambda(\bm{a})} \text{ strongly in } L^2(Q)^{2N} \text{ as } n \rightarrow +\infty.
   $$
   Therefore, $\Lambda$ is compact.

   {Let us finally check that~$\Lambda$ is continuous.
   Let~$\bm{a}^n \to \bm{a}$ strongly in~$L^2(Q)^{2N}$, with~$\bm{a}^n, \bm{a} \in \mathcal{U}$ and let~$\{\Lambda(\bm{a}^{n_k})\}$ be an arbitrary subsequence.
   Since~$\bm{a}^{n_k} \to \bm{a}$ weakly in~$L^2(Q)^{2N}$, the argument above provides a further subsequence that converges to~$\Lambda(\bm{a})$ in~$L^2(Q)^{2N}$.
   Hence, the whole sequence~$\{\Lambda(\bm{a}^n)\}$ converges to~$\Lambda(\bm{a})$ and~$\Lambda$ is continuous.

   Since~$\mathcal{U}$ is bounded, closed and convex, we can apply {\it Schauder's Fixed-Point Theorem} to conclude.}
   
   This ends the proof.
\end{proof}

   We observe that, if~$\{(v^{*,i},w^{*,i})\}_{i=1}^N$ is a Nash equilibrium, in view of~Lemma~\ref{lem:NashLemma}, $(v^{*,i},w^{*,i})$ is given by~\eqref{eq:DirectionalFixedPointEqnNash} for each~$i\in\mathcal{N}$.
   {For each~$j \in \mathcal{N}$, we write
   $$
(v^{*,j},w^{*,j}) = \mathbb{P}_{\mathcal{U}_j}\Big(-\frac{1}{\kappa^j}\,\bm{z}^{*,j}\cdot\bm{u}^*,\ -\frac{1}{\mu^j}\,\psi^{*,j}\theta^*\Big) \in \mathcal{U}_j
\quad \text{and} \quad
\bar{v}^* := \sum_{j=1}^N v^{*,j}, \ \ \bar{w}^* := \sum_{j=1}^N w^{*,j} .
   $$}
   
   In particular, the state vector
   \[
\Big( (\bm u^*,p^*,\theta^*), \big( (\bm z^{*,i},\Pi^{*,i},\psi^{*,i}) \big)_{i=1}^N \Big)
   \]
associated with a Nash equilibrium solves the coupled optimality system
   \begin{equation}\label{eq:OptimalitySystemNash}
\begin{cases}
\bm u^*_t - \nu\Delta\bm u^* + (\bm u^*\cdot\nabla)\bm u^* { + \nabla p^*}
= \theta^* \bm g + {\bar{v}^*}\bm u^* & \text{in } Q,
\\[0.4em]
\theta^*_t - \sigma\Delta\theta^* + \bm u^*\cdot\nabla\theta^*
= { \bar{w}^*}\theta^* & \text{in } Q,\\[0.4em]
- \bm z^{*,i}_t - \nu\Delta\bm z^{*,i}
- (\bm u^*\cdot\nabla)\bm z^{*,i}
+ (\nabla\bm u^*)^\top\bm z^{*,i} + \nabla\Pi^{*,i}
= { \bar{v}^*}\bm z^{*,i} - \psi^{*,i}\nabla\theta^* & \text{in } Q,\\[0.4em]
- \psi^{*,i}_t - \sigma\Delta\psi^{*,i}
- \bm u^*\cdot\nabla\psi^{*,i}
= { \bar{w}^*}\psi^{*,i} + \bm g\cdot\bm z^{*,i} & \text{in } Q,\\[0.4em]
\nabla\cdot\bm u^* = 0,\qquad \nabla\cdot\bm z^{*,i} = \bm 0 & \text{in } Q,\\[0.4em]
\bm u^* = \bm 0,\quad \dfrac{\partial\theta^*}{\partial\bm\nu} = 0,\quad
\bm z^{*,i} = \bm 0,\quad \dfrac{\partial\psi^{*,i}}{\partial\bm\nu} = 0 & \text{on } \Sigma,\\[0.4em]
\bm u^*|_{t=0} = \bm u_0,\qquad \theta^*|_{t=0} = \theta_0 , & \\[0.4em]
\bm z^{*,i}|_{t=T} = { P_H\big[}\alpha^i(\bm u^*|_{t=T}-\bm{u}^T_i)\mathbb I_{\omega_i}{ \big]},\quad
\psi^{*,i}|_{t=T} = \beta^i(\theta^*|_{t=T}-\theta^T_i)\mathbb I_{\omega_i} & 
\end{cases}
   \end{equation}
for every~$i\in\mathcal{N}$.
  
  This system couples the forward Boussinesq dynamics with the backward adjoint equations and the projection-based feedback laws defining the controls of each player.

\begin{theorem}\label{thm:exist_NQE}
   { Assume that the hypotheses~\textnormal{(\textbf{A1})} and~\textnormal{(\textbf{A1}$^\prime$)} hold and let~$\Lambda:\mathcal U\to\mathcal U$ be the operator defined above; no condition on the parameters~$\alpha^i,\beta^i,\kappa^i,\mu^i$ is required.}
   Then the~$N$-player game associated with the controlled Boussinesq system admits at least one Nash quasi-equilibrium.
\end{theorem}

\begin{proof}
   By Lemma~\ref{lemma:5.4}, the operator~$\Lambda$ admits at least one fixed-point~$\bm a^*\in\mathcal U$.
   We will show that every fixed-point of~$\Lambda$ is a Nash quasi-equilibrium.
   This will yield the desired existence result.

   Let us fix~$\bm a\in\mathcal U$ and~$i\in\mathcal N$.
   By putting~$\bm a^{i}=(v^{i},w^{i})$ and~$\tilde{\bm a}^i=(\tilde v^i,\tilde w^i)$, we have the following chain of equivalent assertions:
\begin{equation*}
\begin{aligned}
&\big\langle D_iJ_i(\bm a^{i};\bm a^{-i}),\,\tilde{\bm a}^i-\bm a^{i}\big\rangle \geq 0
\qquad \forall\,\tilde{\bm a}^i\in \mathcal U_i
\\[0.4em]
\Longleftrightarrow\;&
\jjnt_Q \Big(\kappa^i v^{i}+\bm z^i(\bm a)\cdot \bm u(\bm a)\Big) (\tilde v^i-v^{i})\,dx\,dt
\\
&\qquad
+\jjnt_Q \Big(\mu^i w^{i}+\psi^i(\bm a)\theta(\bm a)\Big) (\tilde w^i-w^{i})\,dx\,dt \geq 0,
\quad \forall\,(\tilde v^i,\tilde w^i)\in \mathcal U_i
\\[0.6em]
\Longleftrightarrow\;&
\jjnt_Q \kappa^i\Big(-\frac1{\kappa^i}\bm z^i(\bm a)\cdot \bm u(\bm a)-v^{i}\Big) (\tilde v^i-v^{i})\,dx\,dt
\\
&\qquad
+\jjnt_Q \mu^i\Big(-\frac1{\mu^i}\psi^i(\bm a)\theta(\bm a)-w^{i}\Big) (\tilde w^i-w^{i})\,dt\,dx \leq 0,
\quad \forall\,(\tilde v^i,\tilde w^i)\in \mathcal U_i
\\[0.6em]
\Longleftrightarrow\;&
\bm a^{i}
=
\mathbb{P}_{\mathcal U_i}\!\left(
-\frac1{\kappa^i}\bm z^i(\bm a)\cdot \bm u(\bm a),
-\frac1{\mu^i}\psi^i(\bm a)\theta(\bm a)
\right)
=(\Lambda(\bm a))_i .
\end{aligned}
\end{equation*}

   The first equivalence follows from Lemma~\ref{lem:NashLemma}, which provides the explicit expression of the G\^ateaux derivative~$D_iJ_i$.  
   The second one is the classical characterization of orthogonal projections onto closed convex subsets of the Hilbert space~$L^2(Q)\times L^2(Q)$ {(see, e.g., \cite{ekeland1999convex})}.

   Consequently, from Definition \ref{def:NashNE}~$(b)$, we see that
   \[
\bm a \text{ is a Nash quasi-equilibrium }
\quad\Longleftrightarrow\quad
\forall i\in\mathcal N:\; \bm a^{i}=(\Lambda(\bm a))_i
\quad\Longleftrightarrow\quad
\bm a=\Lambda(\bm a).
   \]

   Thus, every fixed-point of~$\Lambda$ is a Nash quasi-equilibrium. Since Lemma \ref{lemma:5.4} ensures the existence of at least one fixed-point~$\bm a^*\in\mathcal U$, there exists at least one Nash quasi-equilibrium.
\end{proof}

\begin{corollary}\label{cor:NashEquilibrium}
   Assume that the hypotheses of Theorem~\ref{thm:exist_NQE} are satisfied, {that~$d=2$} and that, for every~$i\in\mathcal N$, one has~\eqref{eq:CondnParametersNash}. 
   Then the~$N$-player game admits at least one Nash equilibrium.
\end{corollary}

\begin{proof}
   By Theorem~\ref{thm:exist_NQE}, there exists at least one Nash quasi-equilibrium~$\bm a^*\in\mathcal U$. 
   For every~$i\in\mathcal N$ and every fixed~$\bm a^{*,-i}$, Lemma~\ref{lem:NashLemma} implies that~$\bm a^i\mapsto J_i(\bm a^i;\bm a^{*,-i})$ is strictly convex on~$\mathcal U_i$. 
   Thus, the first-order optimality condition defining the Nash quasi-equilibrium is also sufficient for global optimality and~$\bm a^*$ is a Nash equilibrium.
\end{proof}

{\begin{remark} \label{rem:NashParameters}
   {\rm As in Remark~\ref{rem:checkC0}, the constant~$C$ in Lemma~\ref{lem:NashLemma} depends only on the data, $R$ and the targets, and not on~$\alpha^i$, $\beta^i$, $\kappa^i$ and~$\mu^i$.
   Hence, \eqref{eq:CondnParametersNash} is satisfied whenever, for each player, the Tikhonov parameters are large enough or~$\alpha^i + \beta^i$ is small enough.
   Let us stress that~\eqref{eq:CondnParametersNash} is used only in Corollary~\ref{cor:NashEquilibrium}: the existence of a Nash quasi-equilibrium provided by Theorem~\ref{thm:exist_NQE} holds for arbitrary positive parameters and for~$d = 2$ and~$d = 3$ alike.
   Contrarily, Lemma~\ref{lem:NashLemma} and Corollary~\ref{cor:NashEquilibrium} are stated for~$d=2$, for the reason explained in Remark~\ref{rem:3D}:
   in three dimensions the second order terms are controlled through the~$L^\infty(Q)^2$-norm of the increments, while the Tikhonov terms control their~$L^2(Q)^2$-norm.
}\end{remark}
}

\section{Conclusions and perspectives} \label{sec:Conclusions}

\subsection{On the results}

   This work establishes a comprehensive theoretical framework for analyzing Pareto and Nash equilibria in optimal control problems governed by a coupled Boussinesq fluid-chemical system with multiplicative controls.

   We have introduced a class of optimal control problems where the controls act multiplicatively on both the velocity and temperature fields through the terms~$v\bm{u}$ and~$w\theta$.
   This structure captures realistic physical interactions where control effectiveness depends intrinsically on the system state, leading to strongly nonlinear dynamics that distinguish our model from classical additive control frameworks.

   {We have also proved that the control-to-state mapping is of class~$C^\infty$ for the~$L^\infty$-norm of the controls (Theorem~\ref{thm:IFT}) and transforms weakly convergent sequences of uniformly bounded controls into strongly convergent states (Lemma~\ref{lem:weakStrongCont}); these two properties are the basis of all what follows.}

   In the cooperative multi-objective setting, {we proved that the weighted combinations~$\lambda J_1+(1-\lambda)J_2$ with~$\lambda \in \left]0,1\right[$ possess minimizers which are Pareto equilibria (Theorem~\ref{thm:existPareto}), and that every Pareto equilibrium is a Pareto quasi-equilibrium for some~$\lambda \in [0,1]$.
   In a strongly regularized regime and for~$d=2$, the weighted functional is strictly convex and its unique minimizer is also the unique Pareto quasi-equilibrium (see~Corollary~\ref{CorPareto}).
   Let us emphasize that the existence results, both for Pareto and Nash equilibria (Theorems~\ref{thm:existPareto} and~\ref{thm:exist_NQE}), hold for~$d=2$ and~$d=3$ and require no condition on the parameters, whereas the second-order results are stated for~$d=2$;
   in three dimensions, the coercivity of~$J^{\prime\prime}$ in the~$L^2$-norm must be replaced by the weaker property discussed in Remark~\ref{rem:3D}, and the corresponding second order analysis, including the cone of critical directions, remains to be carried out.}

   In the competitive~$N$-player setting, we defined and analyzed both Nash equilibria and quasi-equilibria. Using the best-response operator~$\Lambda:\mathcal U\to\mathcal U$ and Schauder's Fixed-Point Theorem, we have proved the existence of at least one Nash quasi-equilibrium. Under strict convexity conditions, Nash quasi-equilibria coincide with classical Nash equilibria, characterized by the coupled optimality system~\eqref{eq:OptimalitySystemNash}.

\subsection{Potential continuation and improvements}
\begin{itemize}

\item {The second order analysis in three dimensions, in the framework of~\cite{casas2026boundary,casas2012second}, where the coercivity of~$J^{\prime\prime}$ in the~$L^2$-norm is replaced by the property stated in Remark~\ref{rem:3D} and the critical directions are taken into account.
   Two variants of the problem would deserve to be examined:
   taking~$\omega = \Omega$, with~$\bm{u}^T \in V$ and~$\theta^T \in H^1(\Omega)$, so that the adjoint state becomes a strong solution, or replacing the terminal observation by a distributed one.}

\item  A relevant and conceptually interesting modification of the control process would consist to consider a multiplicative control of the form~$v\bm{u}$ on the boundary.
   This would lead to an essentially new problem, whose analysis has still to be performed.
   
   Indeed, the proof of the G\^ateaux differentiability established in Theorem~\ref{thm:GateauxDerivative} would become substantially more involved.

   Moreover, the adjoint system~\eqref{eq:adjoint}, which is fundamental for the characterization of Nash and Pareto equilibria, would undergo a reformulation.

\item  Recently, local and long-term null controllability have been investigated for a class of Ladyzhenskaya--Smagorinsky--Boussinesq type systems;
   see~\cite{DANYCARALIMACO2024,BARREIRA2024,Barreira}.
   
   In these works, the control actions are distributed and supported on small subsets of the spatial domain.
   In particular, the so-called complete Ladyzhenskaya-Boussinesq model is considered in~\cite{Barreira}:
   \begin{equation}\label{lad.boussines}
   \left\{
   \begin{array}{lll}
   y_{t}-\nabla\cdot\left( \bar{\nu}(\nabla y)Dy\right) + (y\cdot\nabla)y + \nabla P
   = v{\bf1}_{\omega}+\nu_{0}\theta e_{d},
   & \text{in} & Q, \\
   \theta_{t}-\nabla\cdot\left( \bar{\nu}(\nabla\theta)\nabla\theta\right)
   + y\cdot\nabla\theta
   = w{\bf1}_{\omega}
   + \bar{\nu}(\nabla y)Dy:\nabla y,
   & \text{in} & Q, \\
   \nabla\cdot y=0,
   & \text{in} & Q, \\
   y(x,t)=0,\quad \theta(x,t)=0,
   & \text{on} & \Sigma, \\
   y(x,0)=y^{0}(x),\quad \theta(x,0)=\theta^{0}(x) ,
   & &
   \end{array}\right.
   \end{equation}
with
\[
   e_{d} =
   \begin{cases}
      (0,1), & \text{if } d=2,\\
      (0,0,1), & \text{if } d=3.
   \end{cases}
\]
   Here, the effective viscosity is given by
   \begin{equation}\label{eq:nubar}
\bar{\nu}(D) := \nu_{0} + \nu_{1}\,\|D\|_{L^{p}}^{2},
   \end{equation}
where~$p = 2$ or~$3 < p \leq 6$ (in~\cite{DANYCARALIMACO2024}, $\bar{\nu}(D)\equiv 1$).
   On the other hand $D y$ denotes the symmetrized gradient of~$y$, that is,
   \begin{equation}\label{eq:tensor}
D y = \frac{1}{2}\bigl(\nabla y + \nabla^{T} y\bigr),
   \end{equation}
the quadratic term~$D y : \nabla y$ is given by
   \begin{equation}\label{eq:quadraticterm}
D y : \nabla y
:= \sum_{i,j=1}^{N} \frac{1}{2}
\left( \frac{\partial y_{j}}{\partial x_{i}}
+ \frac{\partial y_{i}}{\partial x_{j}} \right)
\frac{\partial y_{i}}{\partial x_{j}} .
   \end{equation}
   
   Motivated by the controllability results obtained for problem~\eqref{lad.boussines}, we propose as an open and challenging research the analysis of Pareto and Nash equilibria associated with the system 
   \begin{equation} \label{eq:Modellad.boussines}
   \begin{cases}
      \bm{u}_t -  \nabla\cdot(\bar{\nu}(\nabla \bm{u}) D\bm{u}) + \left( \bm{u} \cdot \nabla \right) \bm{u} + \nabla p = \theta \bm{g} + v\bm{u}, &\text{ in } Q,\\
      \theta_t - \nabla\cdot(\bar{\nu}(\nabla\theta)\nabla\theta) + \bm{u} \cdot \nabla \theta = w\theta + \bar{\nu}(\nabla\bm{u})D\bm{u}:\nabla\bm{u}, &\text{ in } Q, \\
      \nabla \cdot \bm{u} = 0, &\text{ in } Q,\\
      \dis \bm{u} = 0 \text{ and } \frac{\partial\theta}{\partial\bm{\nu}} = 0, &\text{ on } \Sigma, \\
      \bm{u}|_{t=0} = \bm{u}_0 , \ \  \theta|_{t=0} = \theta_0. &
   \end{cases}
   \end{equation}
\end{itemize}

\section*{Acknowledgments}
The authors thank the anonymous referees for their careful reading of the manuscript and for their suggestions and comments, which contributed significantly to improving the quality of this work. D. Menezes was financed in part by the Coordena\c{c}\~ao de Aperfei\c{c}oamento de Pessoal de N\'ivel Superior - Brasil (CAPES) - Finance Code 001. J. L\'imaco was partially supported by the Conselho Nacional de Desenvolvimento Cient\'ifico e Tecnol\'ogico (CNPq) - grant No. 310860/2023-7 - Brasil.


\begin{thebibliography}{99}

\bibitem{Nash}
J.F. Nash, Noncooperative games, Ann. Math. 54 (1951) 286--295.

\bibitem{EssaysonGameTheory}
J.F. Nash, Essays on Game Theory, Edward Elgar Publishing, Cheltenham, UK, 1996.

\bibitem{Pareto1896}
V. Pareto, Cours d'\'economie politique, Rouge, Lausanne, Switzerland, 1896.

\bibitem{Stackelberg1934}
H. von Stackelberg, Marktform und Gleichgewicht, 1, Springer, Berlin, Germany, 1934.

\bibitem{Lions1986}
J.-L. Lions, Contr\^ole de Pareto de syst\`emes distribu\'es. le cas d'\'evolution, C. R. Acad. Sci. Paris S\'er. I 302 (1986) 413--417.

\bibitem{Lions1994}
J.-L. Lions, Some remarks on Stackelberg's optimization, Math. Models Methods Appl. Sci. 4 (1994) 477--487.

\bibitem{RAMOS2002}
A. Ramos, R. Glowinski, J. Periaux, Nash equilibria for the multiobjective control of linear partial differential equations, J. Optim. Theory Appl. 112 (2002) 457--498.

\bibitem{RAMOS2003}
A. Ramos, Numerical methods for Nash equilibria in multiobjective control of partial differential equations, in: V. Barbu, I. Lasiecka, D. Tiba, C. Varsan (Eds.), Analysis and Optimization of Differential Systems. SEC 2002. IFIP --- The International Federation for Information Processing, Springer, Boston, MA, 2003, p. 121.

\bibitem{FERNANDEZCARA2022165}
E. Fern\'andez-Cara, Chapter 5 - numerical solution of multi-objective optimal control and hierarchic controllability problems, in: E. Tr\'elat, E. Zuazua (Eds.), Numerical Control: Part A, 23, Elsevier, 2022, pp. 165--199.

\bibitem{CARVALHOCARA2020}
P.P. de Carvalho, E. Fern\'andez-Cara, J.B.L. Ferrel, On the computation of Nash and Pareto equilibria for some bi-objective control problems for the wave equation, Adv. Comput. Math. 46 (73) (2020) 1572--9044.

\bibitem{CARVALHOCARALIMACO2025}
P.P. de Carvalho, E. Fern\'andez-Cara, J. L\'imaco, D. Menezes, Y. Thamsten, On Pareto equilibria for some bi-objective optimal control problems, J. Sci. Comput. 40 (2025) 1573--7691.

\bibitem{ArarunaCara2020}
F.D. Araruna, E. Fern\'andez-Cara, L.C. da Silva, Hierarchical exact controllability of semilinear parabolic equations with distributed and boundary controls, Commun. Contemp. Math. 22 (07) (2020) 1950034.

\bibitem{LIMACO2026}
J. L\'imaco, J.C. Barreira, S. Silva, L.P. Yapu, Hierarchical null controllability of a degenerate parabolic equation with nonlocal coefficient, Nonlinear Anal. 89 (2026) 104513.

\bibitem{ARARUNACARASILVA2024}
F.D. Araruna, E. Fern\'andez-Cara, L.C. da Silva, Bi-objective and hierarchical control for the Burgers equation, J. Evol. Equ. 24 (2024) 1424--3202.

\bibitem{CARAIRENE2020}
E. Fern\'andez-Cara, I. Mar\'in-Gayte, Theoretical and numerical results for some bi-objective optimal control problems, Commun. Pure Appl. Anal. 19 (4) (2020) 2101--2126.

\bibitem{CARA2021}
E. Fern\'andez-Cara, I. Mar\'in-Gayte, Bi-objective optimal control of some PDEs: nash equilibria and quasi-equilibria*, ESAIM 27 (2021) 50.

\bibitem{LUZ2024}
T. Takahashi, L. de Teresa, Y. Wu-Zhang, Stackelberg exact controllability for the Boussinesq system, Nonlinear Differ. Equ. Appl. NoDEA 31 (5) (2024) 83.

\bibitem{CARAGUERREROPUEL2006}
E. Fern\'andez-Cara, S. Guerrero, O.Y. Imanuvilov, J.-P. Puel, Some controllability results for the n-dimensional Navier--Stokes and Boussinesq systems with n-1 scalar controls, SIAM J. Control Optim. 45 (1) (2006) 146--173.

\bibitem{DANYJUANMIGUEL2018}
D.N. Huaman, J. L\'imaco, M.R.N. Ch\'avez, Local null controllability of the N-dimensional Ladyzhenskaya--Smagorinsky with N-1 scalar controls, in: Anna Doubova, M. Gonz\'alez-Burgos, F. Guill\'en-Gonz\'alez, M. Mar\'in Beltr\'an (Eds.), Recent Advances in PDEs: Analysis, Numerics and Control, 17 of SEMA SIMAI Springer Series, Springer, Cham, 2018, pp. 139--158.

\bibitem{DANYCARALIMACO2024}
E. Fern\'andez-Cara, J.B. L\'imaco, D. Nina-Huaman, On the controllability of the ``complete'' Boussinesq system, Appl. Math. Optim. 90 (30) (2024).

\bibitem{BOLDRINICARAROJAS2007}
J.L. Boldrini, E. Fern\'andez-Cara, M.A. Rojas-Medar, An optimal control problem for a generalized Boussinesq model: the time dependent case, Rev. Mat. Complut. 20 (2) (2007) 339--366.

\bibitem{Montoya2020}
C. Montoya, Remarks on local controllability for the Boussinesq system with Navier boundary condition, C. R. Math\'ematique 358 (2) (2020).

\bibitem{SILVACARAKEVIN2023}
F.W. Chaves-Silva, E. Fern\'andez-Cara, K.L. Balc'h, J.L.F. Machado, D.A. Souza, Global controllability of the Boussinesq system with Navier-slip-with-friction and Robin boundary conditions, SIAM J. Control Optim. 61 (2) (2023) 484--510.

\bibitem{temam2001navier}
R. Temam, Navier--Stokes Equations: Theory and Numerical Analysis, AMS Chelsea Publishing, Providence, RI, reprint of the 1984 edition, 2001.

\bibitem{boyer2012mathematical}
F. Boyer, P. Fabrie, Mathematical Tools for the Study of the Incompressible Navier--Stokes Equations and Related Models, 183 of Applied Mathematical Sciences, Springer, New York, 2013.

\bibitem{morimoto1992nonstationary}
H. Morimoto, Nonstationary Boussinesq equations, J. Fac. Sci. Univ. Tokyo Sect. IA Math. 39 (1) (1992) 61--75.

\bibitem{lorca1999initial}
S.A. Lorca, J.L. Boldrini, The initial value problem for a generalized Boussinesq model, Nonlinear Anal. 36 (4) (1999) 457--480.

\bibitem{simon1987compact}
J. Simon, Compact sets in the space $L^p(0,T;B)$, Ann. Mat. Pura Appl. 146 (1) (1987) 65--96.

\bibitem{casas2016analysis}
E. Casas, K. Chrysafinos, Analysis of the velocity tracking control problem for the 3D evolutionary Navier--Stokes equations, SIAM J. Control Optim. 54 (1) (2016) 99--128.

\bibitem{casas2026boundary}
E. Casas, M. Mateos, Boundary bilinear control of semilinear parabolic PDEs: quadratic convergence of the SQP method, Appl. Math. Optim. 94 (6) (2026).

\bibitem{jahn2009vector}
J. Jahn, Vector Optimization, Springer, 2009.

\bibitem{alvarez2010multi}
L.J. Alvarez-V\'azquez, N. Garc\'ia-Chan, A. Mart\'inez, M. V\'azquez-M\'endez, Multi-objective Pareto-optimal control: an application to wastewater management, Comput. Optim. Appl. 46 (1) (2010) 135--157.

\bibitem{ekeland1999convex}
I. Ekeland, R. Temam, Convex Analysis and Variational Problems, 28, SIAM, 1999.

\bibitem{casas2012second}
E. Casas, F. Tr\"oltzsch, Second order analysis for optimal control problems: improving results expected from abstract theory, SIAM J. Optim. 22 (1) (2012) 261--279.

\bibitem{aubin1963analyse}
J.-P. Aubin, Un th\'eor\`eme de compacit\'e, C. R. Acad. Sci. Paris 256 (24) (1963) 5042--5044.

\bibitem{lions1969quelques}
J.L. Lions, Quelques m\'ethodes de r\'esolution des probl\`emes aux limites non lin\'eaires, Dunod, 1969.

\bibitem{migorski1995counterexample}
S. Mig\'orski, A counterexample to a compact embedding theorem for functions with values in a Hilbert space, Proc. Am. Math. Soc. 123 (8) (1995) 2447--2449.

\bibitem{BARREIRA2024}
J.C.F. Barreira, J. L\'imaco, Local null controllability of the Smagorinsky--Boussinesq model, Springer Nature Switzerland, Cham, 2024, pp. 49--56.

\bibitem{Barreira}
J.C. Barreira, J. L\'imaco, Local null controllability of the complete N-dimensional Ladyzhenskaya--Boussinesq model, J. Evol. Equ. 26 (4) (2026) 127.

\end{thebibliography}
\end{document}